\documentclass[10pt,reqno]{amsart}

\usepackage[a4paper, margin=1in]{geometry}
\usepackage {color}
\usepackage{amsmath,amsthm,amssymb}
\usepackage{epsfig}
\usepackage{graphicx}
\usepackage{amssymb}
\usepackage{latexsym}
\usepackage{pdfpages}
\usepackage{tikz}
\usepackage{tikz-cd}
\usepackage[T1]{fontenc} 
\usepackage[utf8]{inputenc}

\usepackage{pgf}

\usepackage{ulem} %para poder tachar: \sout{loquequierotachar}

\usepackage{ifpdf}
\newcommand{\res}{\!\!\mathop{\hbox{
                                \vrule height 7pt width .5pt depth 0pt
                                \vrule height .5pt width 6pt depth 0pt}}
                                \nolimits}

\def\z{{\bf z}}

\def\divi{\hbox{\rm div\,}}

\ifpdf %if using pdfLaTeX in PDF mode
  \usepackage[hidelinks]{hyperref}
\else %if using LaTeX or pdfLaTeX in DVI mode
\fi %%% fin del ifpdf

 \usepackage[usenames,dvipsnames]{pstricks}
 \usepackage{epsfig}
 \usepackage{pst-grad} % For gradients
 \usepackage{pst-plot} % For axes

\newtheorem{theorem}{Theorem}[section]
\newtheorem{lemma}[theorem]{Lemma}
\newtheorem{definition}[theorem]{Definition}
\newtheorem{proposition}[theorem]{Proposition}
\newtheorem{corollary}[theorem]{Corollary}
\newtheorem{remark}[theorem]{Remark}
\newtheorem{example}[theorem]{Example}

\newtheorem*{theorem*}{\it Theorem}

\def\divi{\hbox{\rm div\,}}

\def\vint_#1{\mathchoice%
          {\mathop{\kern 0.2em\vrule width 0.6em height 0.69678ex depth -0.58065ex
                  \kern -0.8em \intop}\nolimits_{\kern -0.4em#1}}%
          {\mathop{\kern 0.1em\vrule width 0.5em height 0.69678ex depth -0.60387ex
                  \kern -0.6em \intop}\nolimits_{#1}}%
          {\mathop{\kern 0.1em\vrule width 0.5em height 0.69678ex
              depth -0.60387ex
                  \kern -0.6em \intop}\nolimits_{#1}}%
          {\mathop{\kern 0.1em\vrule width 0.5em height 0.69678ex depth -0.60387ex
                  \kern -0.6em \intop}\nolimits_{#1}}}
\def\vintslides_#1{\mathchoice%
          {\mathop{\kern 0.1em\vrule width 0.5em height 0.697ex depth -0.581ex
                  \kern -0.6em \intop}\nolimits_{\kern -0.4em#1}}%
          {\mathop{\kern 0.1em\vrule width 0.3em height 0.697ex depth -0.604ex
                  \kern -0.4em \intop}\nolimits_{#1}}%
          {\mathop{\kern 0.1em\vrule width 0.3em height 0.697ex depth -0.604ex
                  \kern -0.4em \intop}\nolimits_{#1}}%
          {\mathop{\kern 0.1em\vrule width 0.3em height 0.697ex depth -0.604ex
                  \kern -0.4em \intop}\nolimits_{#1}}}

\def\R{\mathbb R}

\numberwithin{equation}{section}

\def\XXint#1#2#3{{\setbox0=\hbox{$#1{#2#3}{\int}$}
		\vcenter{\hbox{$#2#3$}}\kern-.5\wd0}}

\newcommand{\twopartdef}[4]
{
	\left\{
	\begin{array}{ll}
		#1 & #2 \\
		#3 & #4
	\end{array}
	\right.
}

\def\1{\raisebox{2pt}{\rm{$\chi$}}}

\def\z{{\bf z}}

\definecolor{violet(ryb)}{rgb}{0.53, 0.0, 0.69}
\usepackage{mathtools}
\mathtoolsset{showonlyrefs}
\begin{document}

\title[On the definition of functions of least gradient]
{\bf On the definition of functions of least gradient}

\author{ W. G\'{o}rny}

\address{Wojciech G\'{o}rny
\hfill\break\indent Faculty of Mathematics, Informatics and Mechanics, University of Warsaw
\hfill\break\indent Banacha 2, 02-097 Warsaw, Poland
\hfill\break\indent
{\tt  w.gorny@mimuw.edu.pl }
}

\date{}

\keywords{}

\begin{abstract}
The aim of this note is to study in depth basic properties of functions of least gradient using the modern formalism using Anzellotti pairings. We first show that even on general open domains functions of locally least gradient correspond to solutions of the $1$-Laplace equation, even though one cannot directly express the problem as a minimisation of a given functional. We then exploit this result to revisit the seminal papers of Miranda and Bombieri--De Giorgi--Giusti and give new proofs of their results using the modern formalism. As a consequence of the new proofs, we obtain an explicit correspondence between the vector field in the formulation of the $1$-Laplace equation for a function of locally least gradient and the vector fields associated with its superlevel sets. We also show that under minimal regularity assumptions on the domain bounded functions of locally least gradient have bounded energies and thus the two definitions appearing in the literature agree. In the last part of the paper, we generalise several results from the Bombieri--De Giorgi--Giusti paper, showing that they are not strictly related to functions of least gradient and instead can be formulated simply as extension results for divergence-measure vector fields.
\end{abstract}

\maketitle

%%%%%%%%%%%%%%%%%%%%%%%%%%%%%%%%% FECHA/DATE %%%%%%%%%%%%%%%%%%%%%%%%%%%%%%%%%%%%%%%%%%
%\vspace{-0.5cm}
%\begin{center}\large \today
%\end{center}
%
%\vspace{-0.5cm}
%%%%%%%%%%%%%%%%%%%%%%%%%%%%%%%%%%%%%%%%%%%%%%%%%%%%%%%%%%%%%%%%%%%%%%%%%%%%%%%%%%

\section{Introduction}

Functions of least gradient, i.e., functions which locally minimise the total variation relative to their own boundary data, and the associated variational problem
\begin{equation}\label{intro.eq.leastgradientproblem}
\min \left\{ \int_\Omega |Du|: \quad u \in BV(\Omega), \quad u|_{\partial\Omega} = h \right\},
\end{equation}
called the {\it least gradient problem}, are studied since the 1960s as a model variational problem with linear growth. The foundational papers are the ones of Miranda \cite{Mir} and Bombieri--De Giorgi--Giusti \cite{BGG}, proving that boundaries of superlevel sets of a function of least gradient are area-minimising, which was then used to prove that in dimensions eight and above there exist minimal cones which are not half-spaces (and thus solve the celebrated Bernstein problem).

Its simple form notwithstanding, problem \eqref{intro.eq.leastgradientproblem} already exhibits many properties typical for variational problems with linear growth. In the general setting, they involve minimization of functionals of the form
$$\mathcal{F}(u) = \int_\Omega F(x, u(x), Du(x)) \, dx$$
for functions $F(x,u,p)$ which are convex in $p$ and have linear growth in $p$, i.e.
$$m \vert p \vert \leq F(x,u,p) \leq M(1 + \vert p \vert).$$
The first uniform treatment of such problems was given by Giaquinta, Modica and Sou\v{c}ek  \cite{GMS}. The natural space for solutions of such problems is the $BV$ space of functions of bounded variation and the main difficulty is the lack of reflexivity of this space, which manifests e.g. in the following way: in typical cases, the standard BV theory gives us only compactness of a minimisingsequence with respect to weak* convergence. Then, if we consider a problem with a Dirichlet boundary condition, we lose compactness since the trace operator on the BV space is not continuous with respect to the weak* convergence; it is continuous with respect to the norm convergence or the {\it strict convergence}, i.e., convergence in $L^1$ and convergence of total variations, but in general it is not possible to ensure such convergence. The least gradient problem is thus treated as a model problem for understanding the influence of the Dirichlet boundary condition in variational problems with linear growth; the literature on this topic is vast and we only refer the reader to \cite{Gor2018CVPDE,GMBook,Kli,Mey,ST, SWZ} and the references therein.

A separate question concerns interior regularity of solutions and stability properties. In general, imposing some ellipticity and regularity conditions on $F$ ensures improved regularity of the solution \cite{Bil}; a well-known example is the area functional \cite{MM}. However, for the total variation functional this is not the case due to the singularity at $0$ and the lack of strict convexity. Therefore, in general, solutions may lack uniqueness and exhibit jump-type discontinuities in the interior of the domain. Nonetheless, there are some positive regularity results, but these are mostly formulated in terms of level sets of the solution: first, in $1967$, Miranda in \cite{Mir} considered functions $u \in BV_{\rm loc}(\Omega)$ with the property that for all $g \in BV_{\rm loc}(\Omega)$ with compact support $K \subset \Omega$ we have
\begin{equation*}
\int_{K} |Du| \leq \int_K |D(u+g)|
\end{equation*}
and called them {\it functions of least gradient}. He then proved that this property is stable under convergence in $L^1_{\rm loc}(\Omega)$. Subsequently, in $1969$ Bombieri,  De Giorgi and Giusti in \cite{BGG} showed that boundaries of superlevel sets of a function of least gradient are area-minimising. This allows for an application of classical geometric measure theory results \cite{Sim} which in particular imply that in dimensions up to seven the superlevel sets have no singularities. Subsequently, functions of least gradient were considered in many different contexts: numerical methods for minimal surfaces \cite{Pa1,Pa2,PaPi}; modeling stress in optimal design problems in plasticity \cite{KS0,KS1,KoSt}; formal limits of $p$-harmonic functions as $p \searrow 1$ \cite{Juutinen}; special cases of the Monge--Kantorovich optimal transport problem \cite{DS}; or, in an anisotropic version, in relation to inverse problems in medical imaging, see \cite{JMN,HMN,NTT1} and the references therein.

Let us briefly focus on how exactly functions of least gradient can be viewed as formal limits of $p$-harmonic functions as $p \searrow 1$ \cite{Juutinen}. Consider the $p$-Laplace equation with Dirichlet boundary data
\begin{equation}\label{intro.eq.plaplace}
\twopartdef{- {\rm div} \left(\vert \nabla u \vert^{p-2}\nabla u \right) = 0}{\mbox{in } \Omega;}{u = h}{\mbox{on } \partial\Omega,}
\end{equation}
where $1 < p < \infty$. It is the Euler--Lagrange equation of the following variational problem
$$\min \left\{ \frac{1}{p} \int_\Omega \vert \nabla u \vert^p \, dx: \quad u \in W^{1,p}(\Omega), \quad u|_{\partial\Omega} = h \right\}.$$
Hence, the least gradient problem \eqref{intro.eq.leastgradientproblem} is the formal limit of the variational versions of the $p$-Laplace problems as $p \searrow 1$. A natural question is whether one can, in some generalised way, assign to the least gradient problem an Euler--Lagrange equation which can be understood as a ``$1$-Laplace equation''. The positive answer was given in $2014$ by Maz\'{o}n, Rossi and Segura de Le\'{o}n in the paper \cite{MRL}, where the authors considered the $1$-Laplace equation
\begin{equation}\label{intro.Dirichlet1}
    \left\{\begin{array}{ll}
    \displaystyle -{\rm div} \left( \frac{Du}{\vert Du \vert} \right) = 0 & \hbox{in } \Omega; \\[10pt]
    u = f & \hbox{on } \partial\Omega,
    \end{array}\right.
\end{equation}
gave a precise meaning to this equation, and proved that it is the Euler-Lagrange equation for the least gradient problem. Because of the degeneracy of the above differential operator at the points where the gradient vanishes, the notion of solution needs to be defined very carefully. A different way to obtain the Euler-Lagrange equation, using duality theory from convex analysis, was given by Moradifam in \cite{Moradifam}. Crucially, both characterisations require the domain to be bounded. 

The operator appearing in \eqref{intro.Dirichlet1}, i.e.,
$$\Delta_1 u := {\rm div} \left( \frac{Du}{\vert Du \vert} \right)$$
is called the {\it $1$-Laplacian}. For an overview of problems related to this operator, in particular related to the total variation flow \cite{ABCM,BCN} or image processing (most importantly the total variation denoising, i.e., the Rudin--Osher--Fatemi model \cite{CL,ROF}) see the monograph \cite{ACMBook}. A key item in the definition of solutions to problems related to the $1$-Laplacian are the {divergence-measure vector fields}, {weak normal traces} and {\it Anzellotti pairings} \cite{Anz}; for precise definitions we refer to Section \ref{sec:preliminaries}.

The main goal of this paper is to revisit the foundations of the theory of functions of least gradient. The first of the main results is the extension of the characterisation of functions of least gradient as solutions to the $1$-Laplace equation to all open subsets of $\mathbb{R}^N$. Using this, we then provide alternative proofs of the classical results of Miranda \cite{Mir} and Bombieri--De Giorgi--Giusti \cite{BGG}, revealing in the process a striking previously unknown property of functions of least gradient: whenever $\z \in L^\infty(\Omega,\mathbb{R}^N)$ is a vector field ''calibrating'' the function $u$ of least gradient (in the precise sense given by the previously shown characterisation), then the same vector field calibrates ''calibrates'' all superlevel sets of $u$. Moreover, this result has a partial converse: it is possible to recover the vector field ``calibrating'' $u$ from the ones for the superlevel sets up to the set where $\{ |Du| = 0 \}$. We finally show that two different definitions of functions of least gradient considered in the literature, one involving minimisation in $BV_{\rm loc}(\Omega)$ and the other in $BV(\Omega)$, agree for functions in $L^\infty(\Omega)$. The results are presented in Section~\ref{sec:3}.

A different set of results is presented in Section \ref{sec:4}. These are motivated by the proof strategy in the Bombieri--De Giorgi--Giusti paper, where several technical lemmata are introduced to verify if a function is a function of least gradient. We reformulated these results using the modern formulation involving divergence-measure vector fields and noticed that these technical results can be generalised into extension properties for divergence-free vector fields. We present three such extensions for divergence-free vector fields: for arbitrary vector field and a set with zero $\mathcal{H}^{N-1}$-measure; for continuous vector fields and sets with locally finite $\mathcal{H}^{N-1}$-measure; and vector fields whose normal components are continuous across a locally Lipschitz hypersurface. As a consequence, the obtained results can be applied for different linear growth functionals (for instance, in the particular setting of the anisotropic least gradient problem).

\section{Preliminaries}\label{sec:preliminaries}

\subsection{Divergence-measure vector fields and Anzellotti pairings}

In this Section we give a brief description of the notion of divergence-measure vector fields and the pairing between them and functions of bounded variation given by Anzellotti in \cite{Anz} and its main properties (see also \cite{ACMBook}, \cite{CF}, and \cite{KT}).

Let $\Omega$ be an open set in $\R^N$ for $N \geq 2$ (otherwise the construction is trivial). In the most general setting, we consider vector fields $\z \in L^\infty_{\rm loc}(\Omega, \mathbb{R}^N)$ such that their distributional divergence is a Radon measure, i.e., $\mathrm{div}(\z) \in \mathcal{M}_{\rm loc}(\Omega)$. We denote this space by
$$ \mathcal{DM}^\infty_{\rm loc}(\Omega) = \{ \z \in L^\infty_{\rm loc}(\Omega, \mathbb{R}^N): \,\, \mathrm{div}(\z) \in \mathcal{M}_{\rm loc}(\Omega) \}.$$
We analogously define
$$ \mathcal{DM}^\infty(\Omega) = \{ \z \in L^\infty(\Omega, \mathbb{R}^N): \,\, \mathrm{div}(\z) \in \mathcal{M}(\Omega) \}.$$
The space $\mathcal{DM}^\infty(\Omega)$ corresponds to the space $X_\mu(\Omega)$ in the notation of Anzellotti \cite{Anz}. In both cases, we say that $\z$ is a divergence-measure vector field (in general one can consider also vector fields with different integrability conditions \cite{Sil2005}, but in this paper we only consider locally bounded vector fields). We follow the presentation in \cite[Appendix A]{GMBook} and the first result we recall, on the existence of the weak normal trace of divergence-measure vector fields, is essentially a consequence of the Gagliardo extension theorem.

\begin{theorem}\label{Ap.A.Thm.paring2} 
Let $\Omega$ be  a bounded Lipschitz domain in $\R^N$. Denote
$$BV(\Omega)_c := BV(\Omega) \cap L^{\infty}(\Omega) \cap C(\Omega).$$
Then, there exists a bilinear map
$\langle \z, u\rangle_{\partial \Omega} : \mathcal{DM}^\infty(\Omega) \times BV(\Omega)_c
\rightarrow \R$ such that for all $\z \in C^1(\Omega, \R^N)$ we have
\begin{equation}\label{E1paring}
\langle \z, u\rangle_{\partial \Omega} = \int_{\partial \Omega}u(x) \, \z(x) \cdot \nu^{\Omega}(x) \, d{\mathcal H}^{N-1}
\end{equation}
and for all pairs $(\z,u) \in \mathcal{DM}^\infty(\Omega) \times BV(\Omega)_c$ we have
\begin{equation}\label{E2paring}
\vert \langle \z, u\rangle_{\partial \Omega} \vert \leq  \Vert \z \Vert_{\infty}
\int_{\partial \Omega} \vert u(x) \vert \, d{\mathcal H}^{N-1}.
\end{equation}
Moreover, there exists a linear operator $\gamma : \mathcal{DM}^\infty(\Omega) \rightarrow L^{\infty}(\partial \Omega)$ such that
\begin{equation}\label{E1paring1}
\Vert \gamma(\z) \Vert_{\infty} \leq \Vert \z \Vert_{\infty};
\end{equation}
\begin{equation}\label{E2paring1}
\langle \z, u \rangle_{\partial \Omega} = \int_{\partial \Omega} \gamma(\z)(x) u(x) \, d{\mathcal H}^{N-1} \
\ \ \ {\rm for \ all} \ \ u \in BV(\Omega)_c;
\end{equation}
and
\begin{equation}\label{E3paring1}
\gamma(\z)(x) = \z(x) \cdot \nu^{\Omega}(x) \ \ \ \ \ \ {\rm for \ all} \ \ x \in \partial \Omega \ \ {\rm if} \ \
\z \in C^1(\overline{\Omega}, \R^N).
\end{equation}
The function $\gamma(\z)$ is a weakly defined normal trace on $\partial \Omega$ of $\z$. We will denote $\gamma(\z)$ by $[\z, \nu^{\Omega}]$.
\end{theorem}

We now present the basics of the theory of Anzellotti pairings between a divergence-measure vector field and a function of bounded variation which satisfy a joint compatibility condition. The Anzellotti pairings are objects generalising the pointwise product $\z \cdot \nabla u$, which is not necessarily well-defined if $u \notin W^{1,1}(\Omega)$, and the main reason for their introduction is to provide a generalised integration by parts formula. Following Anzellotti, from now on we consider pairs $(\z, u) \in \mathcal{DM}^\infty(\Omega) \times BV(\Omega)$ such that one of the following conditions holds:
\begin{equation}\label{Ap.A.Condt} \left\{ \begin{array}{lll} (a) \ u \in BV(\Omega) \cap L^{p'}(\Omega), \,\, \z \in
\mathcal{DM}^\infty(\Omega) \,\,\, \mbox{and} \,\,\, \mathrm{div}(\z) \in L^p(\Omega) \ \ \ \mbox{for some} \ \ 1 \leq p \leq N; \\ \\ (b) \ u \in BV(\Omega)_c \,\, \mbox{and} \,\, \z \in \mathcal{DM}^\infty(\Omega).
\end{array}
\right.
\end{equation}
Then, we can define the {\it Anzellotti pairing}, formally defined as a distribution on $\Omega$.

\begin{definition}\label{Ap.A.Par}{\rm Let $(\z, u)$ be such that one of the conditions \eqref{Ap.A.Condt} holds. Then
we define a functional $(\z, Du) : {\mathcal D}(\Omega) \rightarrow \R$ by the formula
$$\langle (\z, Du), \varphi \rangle:= -
 \int_{\Omega} u \, \varphi \, {\rm div}(\z) \, dx - \int_{\Omega} u \, \z \cdot \nabla \varphi \, dx.  $$ }
\end{definition}

Note that under either of the conditions \eqref{Ap.A.Condt} the integrals in the definition become well-defined. Furthermore, the definition was given (following \cite{Anz}) for vector fields and functions with a joint global integrability condition, but it is clear from the definition that everything is well-defined also when all the regularity estimates hold only locally in $\Omega$.

\begin{proposition}\label{prop:radonmeasure}
The functional $(\z, Du)$ defines a Radon measure in $\Omega$. The measures $(\z, Du)$ and $\vert (\z, Du) \vert$ are absolutely continuous with respect to $\vert Du \vert$ and
$$\left\vert \int_{B}  (\z, Du) \right\vert \leq \int_{B} \vert (\z, Du) \vert \leq \Vert \z
\Vert_{L^{\infty}(U)} \int_{B} \vert Du \vert
$$
for all Borel sets $B$ and for all open sets $U$ such that $B \subset U \subset \Omega$. Moreover, by the Radon--Nikodym theorem, there exists a $\vert Du \vert$-measurable function
$$\theta(\z, Du, \cdot) : \Omega \rightarrow \R$$
such that
$$\int_B (\z, Du) = \int_B \theta(\z, Du, x) \, \vert Du \vert \ \ \ \ \ \ \ {\rm for \ all \ Borel \
sets} \ \ B \subset \Omega$$
and
$$\Vert \theta(\z, Du, \cdot)\Vert_{L^{\infty}(\Omega, \vert Du \vert)} \leq \Vert \z \Vert_{\infty}.$$
\end{proposition}

For $u \in W^{1,1}(\Omega)$, we have
\begin{equation}\label{eq:pairinginW11} 
(\z, Du) = \z \cdot \nabla u \, dx
\end{equation}
as measures in $\Omega$. Moreover, we have the following approximation result in the general case.

\begin{lemma}
Assume that $(\z, u)$ satisfies one of the conditions in (\ref{Ap.A.Condt}). If $u_n \in C^{\infty}(\Omega) \cap BV(\Omega)$ converges to $u$ strictly in $BV(\Omega)$, then we have
$$ \lim_{n \rightarrow \infty} \int_\Omega \z \cdot \nabla u_n \, dx = \int_\Omega (\z, Du).$$
\end{lemma}

As a consequence of this approximation result, the usual integration by parts formulas for $C^1$ functions, and the definition of the weak normal trace, we obtain the following important property: the {\it Gauss--Green formula} relating the function $[\z, \nu^{\Omega}]$ and the measure $(\z, Du)$.

\begin{theorem}\label{thm:gaussgreen}
Let $\Omega$ be a bounded Lipschitz domain in $\R^N$ and suppose that $(\z, u)$ satisfies one of the conditions in (\ref{Ap.A.Condt}). Then, we have
\begin{equation}\label{Ap.A.GREEN}
\int_{\Omega} u \, {\rm div}(\z) \, dx + \int_{\Omega} (\z, Du) = \int_{\partial \Omega} [\z, \nu^{\Omega}] \, u \,
d{\mathcal H}^{N-1}.
\end{equation}
\end{theorem}

Finally, we have the following coarea formula for the Anzellotti pairing.

\begin{proposition}\label{prop:coareapairing}
Assume that the pair $(\z, u)$ satisfies one of the conditions in (\ref{Ap.A.Condt}). Then:
\begin{itemize}
\item[(i)] For all $\varphi \in C_{\rm c}(\Omega)$, the function $t \mapsto \langle (\z, D \1_{\{ u > t \}}), \varphi \rangle$ is $\mathcal{L}^1$-measurable and
$$ \langle (\z, Du), \varphi \rangle  = \int_{-\infty}^{+ \infty} \langle (\z, D \1_{\{ u > t \}}), \varphi \rangle \, dt.$$

\item[(ii)] For all Borel sets $B \subset \Omega$, the function $t \mapsto \int_B (\z,  D \1_{\{ u > t \}})$ is $\mathcal{L}^1$-measurable and
$$ \int_B (\z, Du) =  \int_{-\infty}^{+ \infty} \left( \int_B (\z, D \1_{\{ u > t \}}) \right) \, dt;$$

\item[(iii)] $ \theta(\z, Du, x) =  \theta(\z, D \1_{\{ u > t \}}, x)$ $\vert D\1_{\{ u > t \}} \vert$-a.e. in $\Omega$ for $\mathcal{L}^1$-almost all $t \in \R$.
\end{itemize}
\end{proposition}

For additional information concerning the Anzellotti pairings and their applications to various PDE or geometric problems, we refer the reader to the overviews in \cite[Appendix C]{ACMBook} or \cite[Appendix A]{GMBook} and the references therein.

Let us conclude with a comment on the absolute continuity properties of the measure $\mathrm{div}(\z)$ for a divergence-measure vector field $\z$. This topic was studied by \v{S}ilhav\'{y} in \cite{Sil2005}; the results depend in general on the integrability exponent of the vector field, see \cite[Theorem 3.2]{Sil2005} and \cite[Example 3.3]{Sil2005}. Here we recall only the part of the statement for bounded divergence-measure vector fields.

\begin{theorem}\label{thm:silhavy}
Let $\Omega \subseteq \mathbb{R}^N$ be open. Suppose that $\z \in \mathcal{DM}^\infty_{\rm loc}(\Omega)$. Then
\begin{equation*}
\mathrm{div}(\z) \ll \mathcal{H}^{N-1}.
\end{equation*}
\end{theorem}

In particular, sets of $\mathcal{H}^{N-1}$-measure zero are also of $|\mathrm{div}(\z)|$-measure zero (this is actually shown as part of the proof in \cite{Sil2005}). The original statement is given on the full space $\mathbb{R}^N$, but the proof is fully local and therefore the result holds also on every open subset.

\subsection{Functions of least gradient}

The variational problem of minimising the integral of the gradient of a function was first considered by Miranda in \cite{M} and \cite{Mir} in connection to the study of area-minimisingsets. Because this functional has linear growth, the natural energy space for minimisers is the space of functions of bounded variation. The first rigorous definition of solutions, proposed by Miranda in \cite{Mir}, is given in absence of boundary conditions and involves a local minimization of the total variation.

\begin{definition}\label{dfn:leastgradient1}
Let $\Omega \subset \mathbb{R}^N$ be an open set. Given $u \in BV_{\rm loc}(\Omega)$, we say that $u$ is a {\it function of locally least gradient} in $\Omega$, if for all $g \in BV_{\rm loc}(\Omega)$ with compact support $K \subset \Omega$ we have
\begin{equation}
\int_{K} |Du| \leq \int_K |D(u+g)|.
\end{equation}
\end{definition}

In the paper \cite{Mir} in which this notion was formally introduced, these functions are called simply functions of least gradient; following \cite{GMBook}, we added the word 'locally' in order to differentiate between this definition and the one below given by Sternberg, Williams and Ziemer in \cite{SWZ}. 

\begin{definition}\label{dfn:leastgradient2}
Let $\Omega$ be  a bounded Lipschitz domain in $\R^N$. Given $u \in BV(\Omega)$, we say that $u$ is a {\it function of least gradient} in $\Omega$, if for all $g \in BV_{\rm c}(\Omega)$ we have
\begin{equation}
\int_{\Omega} |Du| \leq \int_\Omega |D(u+g)|.
\end{equation}
\end{definition}

On Lipschitz domains, there is one more subtlety. In Definition \ref{dfn:leastgradient2} we take in the comparison functions $g$ with compact support in $\Omega$; in many cases, it is more convenient to take $g$ with zero trace. These two definitions turn out to be equivalent as shown in \cite{SZ1}.

\begin{proposition}\label{prop:equivalencesz}
Let $\Omega$ be  a bounded Lipschitz domain in $\R^N$. Then, $u \in BV(\Omega)$ is a function of least gradient if and only if
\begin{equation}
\int_\Omega|Du|\leq \int_\Omega|Dv|
\end{equation}
for all $v\in BV(\Omega)$ such that $v|_{\partial\Omega} = u|_{\partial\Omega}$.
\end{proposition}

The first two important results on functions of (locally) least gradient are the Miranda stability theorem \cite{Mir} and the Bombieri--De Giorgi--Giusti theorem \cite{BGG} on level sets of functions of least gradient. Let us recall their statements here; we will subsequently revisit them in Section \ref{sec:3}.

\begin{theorem}[Miranda, 1967]\label{thm:mirandaintro}
Let $\Omega \subset \mathbb{R}^N$ be an open set. Suppose that $u_n \in BV_{\rm loc}(\Omega)$ is a sequence of functions of locally least gradient in $\Omega$ and let $u_n \rightarrow u$ in $L^1_{\rm loc}(\Omega)$. Then, $u \in BV_{\rm loc}(\Omega)$ and it is a function of locally least gradient in $\Omega$.
\end{theorem}

The main motivation behind this result, as suggested by the title the paper, is that if we consider a set which is a limit of a sequence of area-minimising sets, then it is itself area-minimising. The second result concerns the connection between functions of locally least gradient to locally area-minimising sets. Consider the following simple setting: if $\Omega \subset \R^3$ is an open set, we have $u \in C^2(\Omega)$ and $|\nabla u| \neq 0$ in $\Omega$, then one can prove that if $u$ locally minimises the integral
\begin{equation}
\int \sqrt{(u_x)^2 + (u_y)^2 + (u_z)^2} \, d\mathcal{L}^3(x,y,z),
\end{equation}
then $u$ satisfies the corresponding Euler-Lagrange equation
\begin{equation}
(u_y^2+ u_z^2) u_{xx} + (u_x^2+ u_z^2) u_{yy} + (u_x^2+ u_y^2) u_{zz} - 2 u_x u_y u_{xy} - 2 u_x u_z u_{xz} - 2 u_y u_z u_{yz} = 0.
\end{equation}
Assuming that the level set $\{ u = t \}$ can be written locally as a graph of a function $f(x,y)$, one can then compute the first and second derivatives of $f$ in terms of $u$, and the above equation reduces to
\begin{equation}
(1+f_y^2) f_{xx} + (1+f_x^2) f_{yy} - 2 f_x f_y f_{xy} = 0,
\end{equation}
which is the minimal surface equation. Therefore, the level set $\{ u = t \}$ is locally area-minimising. A counterpart of this result in the general setting, without any assumptions on the dimension or additional regularity of $u$, was proved in \cite{BGG}.

\begin{theorem}[Bombieri--De Giorgi--Giusti, 1969]\label{chap.1.thm.bgg}
Let $\Omega \subset \mathbb{R}^N$ be an open set. Suppose that $u \in BV_{\rm loc}(\Omega)$ is a function of locally least gradient in $\Omega$. Then, for all $t \in \R$,  the functions $\1_{\{ u > t \}}$ and $\1_{\{ u \geq t \}}$ are also functions of locally least gradient in $\Omega$.
\end{theorem}

The original motivation behind this result was the Bernstein problem: the authors of \cite{BGG} constructed a continuous function of locally least gradient, whose zero level set is a cone in $\mathbb{R}^8$, thus showing that in $\mathbb{R}^8$ there exist area-minimising cones (which is not possible in lower dimensions). From this one can deduce existence of area-minimising surfaces graphs which are not hyperplanes in dimension $N \geq 9$.

\subsection{The $1$-Laplace equation}

Let us now recall the results on the characterisation of functions of least gradient on bounded domains with Lipschitz boundary, shown by Maz\'on, Rossi and Segura de Le\'on in the paper \cite{MRL}. In short, it states that the Euler--Lagrange equation corresponding to the minimisation of total variation is the $1$-Laplace equation, i.e.,
\begin{equation}\label{chap.2.Dirichlet1}
    \left\{\begin{array}{ll}
    \displaystyle -{\rm div} \left( \frac{Du}{\vert Du \vert} \right) = 0 & \hbox{in } \Omega; \\[10pt]
    u = h & \hbox{on } \partial\Omega.
    \end{array}\right.
\end{equation}
The operator
$$\Delta_1 u := {\rm div} \left( \frac{Du}{\vert Du \vert} \right)$$
is called the {\it $1$-Laplacian}. The following definition was introduced in \cite{MRL} (see also \cite{GMBook}).

\begin{definition}\label{chap.2.dfn.weaksolutions}
We say that $u\in BV(\Omega)$ is a {\it weak solution}\index{weak solution!for the isotropic problem} to problem \eqref{chap.2.Dirichlet1} if
there exists a vector field $\z\in L^\infty(\Omega,\R^N)$ with $\|\z\|_\infty \le 1$ satisfying
\begin{gather}
\label{eq:condition1leastgradient} \hskip1.3cm -\divi(\z)=0 \qquad\hbox{in }\mathcal D^\prime(\Omega);\\
\label{eq:condition2leastgradient} (\z,Du)=|Du|;\\
\label{eq:condition3leastgradient} \hskip2.7cm [\z,\nu^\Omega] \in \hbox{\rm sign}(h - u) \qquad\mathcal H^{N-1}\hbox{--a.e. on }\partial\Omega.
\end{gather}
\end{definition}

The main result of \cite{MRL} states that weak solutions in the sense of the above Definition exist for any $h \in L^1(\partial\Omega)$ and they correspond to minimisers of the functional
$$\mathcal{J}_h(u) = \left\{ \begin{array}{ll} \displaystyle
\int_{\Omega}\vert Du \vert + \int_{\partial \Omega} \vert u - h \vert\, d \mathcal H^{N-1} & \hbox{if} \ u \in BV(\Omega);
\\[10pt] +\infty & \hbox{if} \  u \in  L^{\frac N{N-1}}(\Omega) \setminus BV(\Omega).
\end{array}\right.$$
Let us recall a consequence of this result, \cite[Corollary 2.6]{MRL}, which is essentially a restatement of the characterisation stated in a very useful form for the reasoning below. Indeed, one of the aims of this paper is to show the equivalence between conditions similar to (ii) and (iii) on any open set $\Omega \subset \mathbb{R}^N$.

\begin{proposition}\label{prop:mazonrossiseguradeleon}
Let $\Omega$ be a bounded Lipschitz domain in $\R^N$. Take any $h \in L^1(\partial\Omega)$. For $v \in BV(\Omega)$ satisfying $v|_{\partial\Omega} = h$, the following conditions are equivalent:
\begin{itemize}
\item[(i)] $\mathcal{J}_h(v) \leq \mathcal{J}_h(u)$ for all $u\in BV(\Omega)$.

\item[(ii)] $v$ is a weak solution to problem \eqref{chap.2.Dirichlet1}.

\item[(iii)] $v$ is a function of least gradient.
\end{itemize}
\end{proposition}

This result shows that the natural formulation of the following minimisation problem, called the {\it least gradient problem}
\begin{equation}\label{eq:leastgradientproblem}
\min \left\{ \int_\Omega \vert Du \vert: \quad u \in BV(\Omega), \quad u|_{\partial\Omega} = h \right\}
\end{equation}
is the minimisation of $\mathcal{J}_h$. Indeed, it is possible that the least gradient problem as defined above has no solutions since the boundary condition is violated; this can happen due to geometry of the domain~\cite{SWZ} or lack of regularity of the boundary data \cite{ST}. A sufficient condition is that $\Omega$ is strictly convex and $h$ is continuous $\mathcal{H}^{N-1}$-a.e.; for an overview see \cite{GMBook}. As shown in \cite{MRL}, the relaxation of the functional appearing in \eqref{eq:leastgradientproblem} is exactly the functional $\mathcal{J}_h$, and the relaxed problem always has a solution (at the cost of the boundary condition being satisfied in a weaker sense).

\section{Characterisation on open sets}\label{sec:3}

Our first goal in this Section is to extend the results of \cite{MRL} concerning the characterisation of the $1$-Laplace equation to general open sets. The main difficulty is that, since we need to work with functions in $BV_{\rm loc}(\Omega)$, the energies become infinite and the trace is not necessarily well-defined; therefore, we cannot introduce a functional similar to $\mathcal{J}_h$ and use it in the proof of the characterisation. We will thus work using an interior approximation by open bounded sets with smooth boundary, the characterisation of \cite{MRL}, and limiting arguments.

\begin{theorem}\label{thm:characterisationonopensets}
Suppose that $\Omega \subset \mathbb{R}^N$ is an open set. Then, a function $u \in BV_{\rm loc}(\Omega)$ is a function of locally least gradient if and only if there exists a vector field $\z\in L^\infty(\Omega,\R^N)$ with $\|\z\|_\infty \le 1$ satisfying
\begin{gather}
\label{eq:condition1locallyleastgradient} \hskip1.3cm -\divi(\z)=0 \qquad\hbox{in }\mathcal D^\prime(\Omega);\\
\label{eq:condition2locallyleastgradient}  (\z,Du)=|Du|.
\end{gather}
\end{theorem}

\begin{proof}
{\bf Step 1.} First, observe that any open set $\Omega \subset \mathbb{R}^N$ can be approximated from the inside by an increasing sequence of bounded open sets with smooth boundary. Indeed, assuming additionally that $\Omega$ is bounded, we can take $\Omega_\varepsilon = \{ x \in \Omega: \, \mbox{dist}(x, \partial\Omega) > \varepsilon \}$, mollify its characteristic function $\chi_{\Omega_\varepsilon}$ with a standard kernel of radius $\frac{\varepsilon}{2}$ (the result is denoted by $f_\varepsilon$) and take an approximating set $\Omega'$ to be $f_\varepsilon^{-1}((t,\infty))$ for a 
small enough regular value $t > 0$ of $f_\varepsilon$. If $\Omega$ is unbounded, we perform this construction for $\Omega \cap B(0,r_n)$ with $r_n \rightarrow \infty$ and use a diagonal argument. By taking $\varepsilon_n$ converging rapidly enough to $0$, we can ensure that the corresponding sequence of approximating sets is increasing and their union equals $\Omega$. From now on, we denote this sequence of approximations by $\Omega_n \Subset \Omega$.

We now prove that whenever $u \in BV_{\rm loc}(\Omega)$ is a function for which there exists a vector field satisfying the conditions \eqref{eq:condition1locallyleastgradient}--\eqref{eq:condition2locallyleastgradient}, it is a function of locally least gradient. Take any $g \in BV_{\rm loc}(\Omega)$ with compact support $K \subset \Omega$. Then, for sufficiently large $n$ it holds that $K \Subset \Omega_n \Subset \Omega$. Take such $n$; then, $u \in BV(\Omega_n)$ and it solves the Dirichlet problem for the $1$-Laplace equation with boundary data $h = u|_{\partial\Omega_n}$. Indeed, conditions \eqref{eq:condition1locallyleastgradient}--\eqref{eq:condition2locallyleastgradient} correspond exactly to conditions \eqref{eq:condition1leastgradient}--\eqref{eq:condition2leastgradient}, while condition \eqref{eq:condition3leastgradient} is automatically satisfied for these boundary data. Therefore, Proposition \ref{prop:mazonrossiseguradeleon} implies that $u$ is a~function of least gradient on $\Omega_n$, hence for all $v \in BV_{\rm c}(\Omega_n)$ we have
\begin{equation}
\int_{\Omega_n} |Du| \leq \int_{\Omega_n} |D(u+v)|.
\end{equation}
Since $g \in BV(\Omega_n)$ and it has compact support in $\Omega_n$, it is admissible in this inequality, hence
\begin{equation}
\int_{K} |Du| + \int_{\Omega_n \setminus K} |Du|  = \int_{\Omega_n} |Du| \leq \int_{\Omega_n} |D(u+g)| = \int_{K} |D(u+g)| + \int_{\Omega_n \setminus K} |D(u+g)|.
\end{equation}
However, $g = 0$ on $\Omega_n \setminus K$, so the integrals over $\Omega_n \setminus K$ cancel out. Therefore,
\begin{equation}
\int_{K} |Du| \leq \int_{K} |D(u+g)|,
\end{equation}
and consequently $u$ is a function of locally least gradient in $\Omega$.

{\flushleft \bf Step 2.} In the other direction, assume that $u$ is a function of locally least gradient in $\Omega$. Then, it is a function of least gradient in $\Omega_n$ for all $n$: indeed, take any $g \in BV(\Omega_n)$ with compact support $K \subset \Omega_n$. Then it also has compact support in $\Omega$ and (with a similar calculation as above) we get
\begin{align}
\int_{\Omega_n} |Du| = \int_{K} |Du| + \int_{\Omega_n \setminus K} |Du| &\leq \int_{K} |D(u+g)| + \int_{\Omega_n \setminus K} |Du| \\
&= \int_{K} |D(u+g)| + \int_{\Omega_n \setminus K} |D(u+g)| = \int_{\Omega_n} |D(u+g)|,
\end{align}
so $u$ is a function of least gradient in each $\Omega_n$. Now, by Proposition \ref{prop:mazonrossiseguradeleon}, the fact that $u$ is a function of least gradient in every $\Omega_n$ generates a family of vector fields $\mathbf{z}_n \in L^\infty(\Omega_n, \mathbb{R}^N)$ such that $\|\z_n \|_\infty \le 1$ and
\begin{gather}
\label{eq:condition1zn} \hskip1.3cm -\divi(\z_n)=0 \qquad\hbox{in }\mathcal D^\prime(\Omega_n);\\
\label{eq:condition2zn} (\z_n,Du)=|Du| \quad \text{as measures on } \Omega_n;\\
\label{eq:condition3zn} \hskip2.7cm [\z_n,\nu^{\Omega_n}] \in \hbox{\rm sign}(u|_{\partial\Omega_n} - u) \qquad\mathcal H^{N-1}\hbox{--a.e. on }\partial\Omega_n.
\end{gather}
Note that condition \eqref{eq:condition3zn} is empty. As for conditions \eqref{eq:condition1zn}--\eqref{eq:condition2zn}, we will construct a limit vector field $\mathbf{z} \in L^\infty(\Omega, \mathbb{R}^N)$ in such a way that these properties are preserved in the limit. Since the sequence $\{ \Omega_n \}$ is increasing, note that for every $m \geq n$ the vector field $\mathbf{z}_m$ is well-defined on $\Omega_n$ and satisfies the properties \eqref{eq:condition1zn}--\eqref{eq:condition2zn} on $\Omega_n$. 

We now extend $\mathbf{z}_n \in L^\infty(\Omega_n, \mathbb{R}^N)$ to $\overline{\mathbf{z}}_n \in L^\infty(\Omega, \mathbb{R}^N)$ by the formula
\begin{equation}\label{eq:definitionofextendedz}
\overline{\mathbf{z}}_n(x) := \left\{ \begin{array}{ll} \mathbf{z}_n(x)  \quad &\hbox{if} \ x \in \Omega_n; \\ \\ 0 \quad &\hbox{if} \ x \notin  \Omega_n.\end{array}\right.
\end{equation}
Then, $\overline{\mathbf{z}}_n$ has a weakly* convergent subsequence; we denote the limit by $\mathbf{z}$ and claim that it has the desired properties. Clearly, we have $\| \z \|_\infty \leq 1$, and it remains to prove that \eqref{eq:condition1locallyleastgradient}--\eqref{eq:condition2locallyleastgradient} hold.

Indeed, let $\varphi \in C_{\rm c}^\infty(\Omega)$ be a test function. Denote $K = \text{supp}(\varphi)$; then $K \Subset \Omega_n$ for large enough $n$. But then,
\begin{equation}
\int_\Omega \mathbf{z} \cdot \nabla \varphi\, dx = \int_{\Omega_n} \mathbf{z} \cdot \nabla \varphi\, dx = \lim_{m \rightarrow \infty} \int_{\Omega_n} \mathbf{z}_m \cdot \nabla \varphi\, dx = 0,
\end{equation}
where the first equality follows from the condition on the support of $\varphi$, the second from the weak* convergence of $\overline{\mathbf{z}_n}$, and the last from the fact that $\mathbf{z}_m$ satisfies  \eqref{eq:condition1zn} on $\Omega_n$ for sufficiently large $m$. Therefore, condition \eqref{eq:condition1locallyleastgradient} is satisfied. 

{\flushleft \bf Step 3.} We now prove that \eqref{eq:condition2locallyleastgradient} is satisfied. Note that since $\| \z \|_\infty \leq 1$ and $\mathrm{div}(\z) = 0$, the vector field $\z$ is admissible in the Anzellotti pairing for any $u \in BV_{\rm loc}(\Omega)$. Since $(\z,Du)$ and $|Du|$ are Radon measures, to verify \eqref{eq:condition2locallyleastgradient} it is enough to prove that
\begin{equation}\label{eq:pairingfortestfunctions}
\int_\Omega\varphi\,d(\z,Du)=\int_\Omega\varphi\,d|Du|
\qquad\hbox{for every }\varphi\in C^\infty_{\rm c}(\Omega).
\end{equation}
To this end, fix any $\varphi\in C^\infty_{\rm c}(\Omega)$ and denote $K := \text{supp}(\varphi)$. Pick $n$ large enough so that $K \Subset\Omega_{n}$; since~$\Omega_n$ is an increasing sequence, we have
$$ K \Subset \Omega_{m} \Subset \Omega $$
and $\varphi\in C^\infty_{\rm c}(\Omega_m)$ for all $m \geq n$. Therefore, \eqref{eq:condition2zn} yields
\begin{equation}\label{eq:zmonisleastgradientonOmegan}
\int_{\Omega_m}\varphi\,d(\z_m,Du)=\int_{\Omega_m}\varphi\,d|Du|=\int_{\Omega}\varphi\,d|Du|.
\end{equation}
Since $\mathrm{div}(\z_m) = 0$ in $\mathcal D^\prime(\Omega_m)$, by definition of the pairing we have
\begin{equation}\label{eq:pairingfortestfunctions2}
\int_{\Omega_m} \varphi \, d(\z_m,Du) = -\int_{\Omega_m} u \, \z_m \cdot \nabla \varphi \, dx,
\end{equation}
and, since $u\nabla\varphi \in L^1(\Omega,\R^N)$ and $\overline{\z}_m \rightharpoonup\z$ weakly* in $L^\infty(\Omega,\R^N)$, passing to the limit $m \rightarrow \infty$ we get
\[
\lim_{m \rightarrow \infty} \int_{\Omega_m} u \,\z_m \cdot \nabla \varphi \, dx = \lim_{m \rightarrow \infty} \int_\Omega \overline{\z}_m \cdot \big(u \nabla \varphi \big) \, dx = \int_\Omega \z \cdot \big(u \nabla \varphi \big) \, dx.
\]
But then, $\mathrm{div}(\z) = 0$ in $\mathcal D^\prime(\Omega)$ implies that
$$ \lim_{m \rightarrow \infty} \int_{\Omega_m} \varphi \, d(\z_m,Du) = -
\int_\Omega \z \cdot \big(u \nabla \varphi \big) \, dx = \int_\Omega \varphi \, d(\z,Du).
$$
The above equation together with \eqref{eq:zmonisleastgradientonOmegan} proves
\[
\int_\Omega\varphi\,d(\z,Du)=\int_\Omega\varphi\,d|Du|,
\]
which is equivalent to \eqref{eq:pairingfortestfunctions}, concluding the proof.
\end{proof}

We now revisit the first result on least gradient functions, i.e., the Miranda convergence theorem, and provide an alternative proof using the newly obtained characterisation of functions of locally least gradient (Theorem \ref{thm:characterisationonopensets}).

\begin{theorem}\label{thm:miranda}
Let $\Omega \subset \mathbb{R}^N$ be an open set. Suppose that $u_n \in BV_{\rm loc}(\Omega)$ is a sequence of functions of locally least gradient in $\Omega$ and let $u_n \rightarrow u$ in $L^1_{\rm loc}(\Omega)$. Then, $u \in BV_{\rm loc}(\Omega)$ and it is a function of locally least gradient in $\Omega$.
\end{theorem}

\begin{proof}
Since for all $n \in \mathbb{N}$ the function $u_n \in BV_{\rm loc}(\Omega)$ is of locally least gradient, by Theorem \ref{thm:characterisationonopensets} there exists a family of vector fields $\mathbf{z}_n \in L^\infty(\Omega, \mathbb{R}^N)$ with $\| \mathbf{z}_n \|_\infty \leq 1$ satisfying the conditions \eqref{eq:condition1locallyleastgradient}--\eqref{eq:condition2locallyleastgradient}, i.e.,
\begin{gather}
\hskip1.3cm -\divi(\z_n)=0 \qquad\hbox{in }\mathcal D^\prime(\Omega);\\
(\z_n ,Du_n) = |Du_n|.
\end{gather}
Passing to a subsequence if necessary, we obtain that there exists $\mathbf{z} \in L^\infty(\Omega, \mathbb{R}^N)$ with $\| \mathbf{z} \|_\infty \leq 1$ such that $\z_n \rightharpoonup^* \z$ weakly* in $L^\infty(\Omega, \mathbb{R}^N)$. We claim that this vector field satisfies conditions \eqref{eq:condition1locallyleastgradient}--\eqref{eq:condition2locallyleastgradient} for the function $u$, which by Theorem \ref{thm:characterisationonopensets} will imply that $u$ is a function of locally least gradient.

First we see that the divergence condition is immediate: for any test function $\varphi \in C_{\rm c}^\infty(\Omega)$
\begin{equation}
\int_\Omega \mathbf{z} \cdot \nabla \varphi\, dx = \lim_{n \rightarrow \infty} \int_{\Omega} \mathbf{z}_n \cdot \nabla \varphi\, dx = 0
\end{equation}
by the weak* convergence of $\z_n$, so $\mathrm{div}(\z) = 0$ in the distributional sense.

We now prove that the second condition holds. To this end, take any $\varphi \in C^\infty_{\rm c}(\Omega)$. Since $\operatorname{div}(\z_n) = 0$, from the definition of the pairing $(\z_n, D u_n)$ we get
\begin{equation}
\langle (\z_n, D u_n), \varphi \rangle = -\int_\Omega u_n \, \varphi \, \operatorname{div}(\z_n) \, dx - \int_\Omega u_n \, (\z_n \cdot \nabla \varphi) \, dx = - \int_\Omega u_n \, (\z_n \cdot \nabla \varphi) \, dx.
\end{equation}
We now claim that
\begin{equation}\label{eq:mirandalimitzn}
\lim_{n\to\infty} \left( -\int_\Omega u_n \, (\z_n \cdot \nabla \varphi) \, dx \right) = -\int_\Omega u \, (\z \cdot \nabla \varphi) \, dx.
\end{equation}
Indeed,
\begin{align*}
\left| \int_\Omega u_n \, (\z_n \cdot \nabla \varphi) \, dx - \int_\Omega u \, (\z \cdot \nabla \varphi) \, dx \right| 
&= \left| \int_\Omega (u_n - u) \, \z_n \cdot \nabla \varphi \, dx + \int_\Omega u \, (\z_n - \z) \cdot \nabla \varphi \, dx \right| \\
&\le \left| \int_\Omega (u_n - u) \, \z_n \cdot \nabla \varphi \, dx \right| 
   + \left| \int_\Omega u \, (\z_n - \z) \cdot \nabla \varphi \, dx \right|.
\end{align*}
The first term converges to zero, since $\nabla \varphi$ is compactly supported, $\|\z_n\|_\infty \le 1$ and $u_n \rightarrow u$ in $L^1_{\rm loc}(\Omega)$. Also the second term converges to zero: since $\nabla \varphi$ is compactly supported and $u \in L^1_{\rm loc}(\Omega)$, so $u \nabla \varphi$ lies in $L^1(\Omega, \mathbb{R}^N)$, it follows from the weak* convergence of $\z_n$. Therefore, the claim \eqref{eq:mirandalimitzn} holds.

Using that $\operatorname{div}(\z) = 0$ in a similar way as we did for $\z_n$, by \eqref{eq:mirandalimitzn}
for every $\varphi \in C^\infty_{\rm c}(\Omega)$ it holds that
\begin{equation}
\lim_{n\to\infty} \langle (\z_n, D u_n), \varphi \rangle = \langle (\z, Du), \varphi \rangle.
\end{equation}
In other words, $(\z_n, D u_n) \rightarrow (\z, Du)$ as distributions. Furthermore, since we have $(\z_n, D u_n) = |Du_n|$ for all $n \in \mathbb{N}$ , the limit measure $(\z, Du)$ is nonnegative. Thus, since $(z, Du) \leq |Du|$, for every open set $A \subset \Omega$ such that $|Du|(\partial A) = 0$
\begin{equation}
|Du|(A) \geq (\z, Du)(A) = \liminf_{n\to\infty} (\z_n, Du_n)(A) = \liminf_{n\to\infty} |D u_n|(A) \ge |Du|(A).
\end{equation}
Consequently, all these inequalities are equalities, and $(\z, Du) = |Du|$ on all continuity sets of $|Du|$. Since $(\z, Du) \ll |Du|$, by the $\pi-\lambda$ lemma this implies they agree on all Borel sets. 

Therefore, $\z$ is a vector field satisfying both conditions \eqref{eq:condition1locallyleastgradient}--\eqref{eq:condition2locallyleastgradient} with respect to $u$. Applying Theorem \ref{thm:characterisationonopensets}, we obtain that $u$ is a function of locally least gradient, which concludes the proof.
\end{proof}

We now briefly describe how Anzellotti-type arguments can be used to provide alternative proofs of the main results of \cite{BGG}. The first result we consider is \cite[Theorem 1]{BGG} cited below.

\begin{theorem}\label{thm:bggtheorem1}
Let $\Omega \subset \mathbb{R}^N$ be an open set. Suppose that $u \in BV_{\rm loc}(\Omega)$ is a function of locally least gradient in $\Omega$. Then, for all $t \in \R$,  the functions $\1_{\{ u > t \}}$ and $\1_{\{ u \geq t \}}$ are also functions of locally least gradient in $\Omega$.
\end{theorem}

In fact, we provide two proofs, based on slightly different arguments involving standard properties of Anzellotti pairings. The first proof follows more or less the structure of the original proof and replaces an argument based on the co-area formula by truncation properties of the Anzellotti pairing. Both proofs reveal an interesting property of functions of locally least gradient

\begin{proof}[Proof of Theorem \ref{thm:bggtheorem1}, version 1]
By Theorem \ref{thm:characterisationonopensets}, there exists a vector field $\z \in L^\infty(\Omega)$ with $\| \z \|_\infty \leq 1$, $\mathrm{div} \, \z = 0$ in $\Omega$ and $(\z,Du) = |Du|$. We claim that the same vector field can be used in Theorem \ref{thm:characterisationonopensets} also for the characteristic functions of superlevel sets of $u$; clearly, it is enough to verify that $(\z, D\chi_{\{ u > t \}}) = |D\chi_{\{ u > t \}}|$.

First, note that since the functions $T_1(x) = \max(x - t, 0)$ and $T_2(x) = \min(x, t)$ are truncations at level $t$ from different sides, on every bounded Borel set we have
$$ |Du| = (\z, Du) = (\z, DT_1(u)) + (\z, DT_2(u)) \leq |DT_1(u)| + |DT_2(u)| = |Du|,$$
so by Proposition \ref{prop:radonmeasure} we have
$$ (\z, DT_1(u)) = |DT_1(u)| \quad \mbox{and} \quad (\z, DT_2(u)) = |DT_2(u)|$$
as measures, which proves that $T_1(u)$ and $T_2(u)$ are functions of locally least gradient (with the same associated vector field $\z$). 

Now, set 
$$ u_{t, \varepsilon} := \frac{1}{\varepsilon} \min(\varepsilon, \max(u - t, 0)) $$
and observe that as a combination of rescaling by a constant, $T_1(u)$ and $T_2(u)$ with different parameters, it is again a function of locally least gradient (with the same associated vector field $\z$). Letting $\varepsilon \rightarrow 0$, we see that $u_{t, \varepsilon} \rightarrow \chi_{\{ u > t \}}$ in $L^1_{\rm loc}(\Omega)$ for all $t \in \mathbb{R}$, so by Miranda's theorem (Theorem \ref{thm:miranda}) $\chi_{\{ u > t \}}$ is a function of locally least gradient, and as a consequence of that proof it again has the same associated vector field $\z$.

Finally, note that $\{ u \geq t \} = \{ u > t 
\}$ up to a set of measure zero if and only if $\mathcal{L}^N(\{ u = t \}) = 0$. There can be at most countably many $t$ for which this fails, and it is enough to approximate such $\chi_{\{ u \geq t \}}$ with $\chi_{\{ u > t_n \}}$ where $t_n \uparrow t$ and $\mathcal{L}^N(\{ u = t_n \}) = 0$; then, by Miranda's theorem (Theorem \ref{thm:miranda}) $\chi_{\{ u \geq t \}}$ is a function of locally least gradient, and as a consequence of its proof it again has the same associated vector field $\z$.
\end{proof}

The second proof is based on the co-area formula for the Anzellotti pairing, but in this way we can only show that the vector field $\z$ works only for $\mathcal{L}^1$-a.e. $t \in \mathbb{R}$.

\begin{proof}[Proof of Theorem \ref{thm:bggtheorem1}, version 2]
Let $\z$ be the vector field associated to $u$ by Theorem \ref{thm:characterisationonopensets}. By the usual co-area formula and the co-area formula for the Anzellotti pairing (Proposition \ref{prop:coareapairing}), for any Borel set $B \subset \Omega$ we have
\begin{equation}
\int_B |Du| = \int_B (\z, Du) = \int_{\mathbb{R}} \int_B (\z, D\chi_{\{ u > t \}}) \, dt \leq \int_{\mathbb{R}} \int_B |D\chi_{\{ u > t \}}| \, dt = \int_B |Du|,  
\end{equation}
so by Proposition \ref{prop:radonmeasure} all equalities are equalities. In particular, for $\mathcal{L}^1$-a.e. $t \in \mathbb{R}$ we have
$$ (\z, D\chi_{\{ u > t \}}) = |D\chi_{\{ u > t \}}| $$
as measures. The other requirements on $\z$ are also satisfied, so by Theorem \ref{thm:characterisationonopensets} the function $\chi_{\{ u > t \}}$ is a function for locally least gradient for $\mathcal{L}^1$-a.e. $t \in \mathbb{R}$. We then proceed as in the previous proof for the remaining sets (i.e., $\{ u > t \}$ for all other $t$, and $\{ u \geq t \}$ for all $t$).
\end{proof}

The most important takeaway from these two proofs is the following observation.

\begin{corollary}
Let $u$ be a function of locally least gradient in an open set $\Omega \subset \mathbb{R}^N$. Then, if $\z$ is a vector field associated to $u$ through Theorem \ref{thm:characterisationonopensets}, then for every $t \in \mathbb{R}$ the same vector field $\z$ is a vector field associated to $\chi_{\{ u > t \}}$ (or $\chi_{\{ u \geq t \}}$) through Theorem \ref{thm:characterisationonopensets}.
\end{corollary}

A natural question is whether Theorem \ref{thm:bggtheorem1} has the following converse: assuming that $u \in BV_{\rm loc}(\Omega)$ is such that for all $t \in \mathbb{R}$ the function $\chi_{\{ u > t \}}$ has locally least gradient, is $u$ of locally least gradient? For Lipschitz domains and functions of least gradient, the answer to this question is positive: whenever $u \in BV(\Omega)$ is such that all its superlevel sets are area-minimising, then it is a function of least gradient. This argument is based on the co-area formula and first appeared in the proof of \cite[Theorem 3.6]{SWZ} (see also \cite[Theorem 3.19]{Maz}). Indeed, let $u \in BV(\Omega)$ be such that for almost all $t \in \mathbb{R}$ the function $\chi_{\{ u > t \} }$ is a function of least gradient. Then, for any $v \in BV(\Omega)$ with $u = v$ on $\partial\Omega$ we have
\begin{equation}\label{eq:applicationofcoarea}
\int_\Omega |Du| = \int_\mathbb{R} P(\{ u > t \}, \Omega) \, dt \leq \int_\mathbb{R} P(\{ v > t \}, \Omega) \, dt = \int_\Omega |Dv|,
\end{equation}
since $u = v$ on $\partial\Omega$ implies that $\chi_{\{ u > t \}} = \chi_{\{ v > t \}}$ on $\partial\Omega$ for a.e. $t \in \mathbb{R}$ (this follows from the pointwise characterisation of the trace, see e.g. \cite[Lemma 5.20]{GMBook}). Thus, Definition \ref{dfn:leastgradient2} implies that $u$ is a function of least gradient; note that here we used the assumption that $\Omega$ has Lipschitz boundary. For general open domains, we can show that the converse of Theorem \ref{thm:bggtheorem1} also holds. 

\begin{corollary}\label{cor:conversetobgg}
Let $u \in BV_{\rm loc}(\Omega)$. Then, $u$ is of locally least gradient if and only if for all (equivalently: $\mathcal{L}^1$-almost all) $t \in \mathbb{R}$ the function $\chi_{\{ u > t \}}$ is a function of locally least gradient.
\end{corollary}

The same result holds for $\{ u \geq t \}$ in place of $\{ u > t \}$; to see this, either replicate exactly the proof below or notice that these sets agree up to a set of $\mathcal{L}^N$-measure zero for $\mathcal{L}^1$-almost all $t \in \mathbb{R}$.

\begin{proof}
First assume that for $\mathcal{L}^1$-almost all $t \in \mathbb{R}$ the function $\chi_{\{ u > t \}}$ is a function of locally least gradient
Let $v \in BV_{\rm loc}(\Omega)$ be such that $K := \mathrm{supp}(u - v) \Subset \Omega$. We need to verify that
\begin{equation}
\int_K |Du| \leq \int_K |Dv|.
\end{equation}
Taking $U \Subset \Omega$ to be an open bounded set with Lipschitz boundary containing $K$, we get
\begin{equation}
\int_U |Du| = \int_{U \setminus K} |Du| + \int_K |Du|
\end{equation}
and similarly
\begin{equation}
\int_U |Dv| = \int_{U \setminus K} |Dv| + \int_K |Dv|.
\end{equation}
Since $u = v$ on $U \setminus K$, the integrals over $U \setminus K$ coincide. Then, since for almost all $t \in \mathbb{R}$ the function $\chi_{\{ u > t \}}$ is a function of locally least gradient, by an argument as in the proof of \eqref{eq:applicationofcoarea} we see that 
$$\int_U |Du| = \int_\mathbb{R} P(\{ u > t \}, U) \, dt \leq \int_\mathbb{R} P(\{ v > t \}, U) \, dt = \int_U |Dv|,$$
so also
$$\int_K |Du| \leq \int_K |Dv|$$
and consequently $u$ is a function of locally least gradient. But then Theorem \ref{thm:bggtheorem1} implies that $\chi_{\{ u > t \}}$ is a function of locally least gradient for all $t \in \mathbb{R}$ (hence also for $\mathcal{L}^1$-almost all $t \in \mathbb{R}$).
\end{proof}

Below we provide another viewpoint on the converse to Theorem \ref{thm:bggtheorem1}. In the new proofs of Theorem \ref{thm:bggtheorem1}, we have shown that if $u$ is a function of locally least gradient, the associated divergence-free vector field $\z \in L^\infty(\Omega, \mathbb{R}^N)$ with $\| \z \|_\infty \leq 1$ which satisfies $(\z, Du) = |Du|$ has the property that it can be used in the $1$-Laplace characterisation of all level sets: namely, we have
$$ (\z, D\chi_{\{ u > t\}}) = |D\chi_{\{ u > t\}}|$$
for all $t \in \mathbb{R}$. We now ask the converse question: if for all $t \in \mathbb{R}$ there exists a divergence-free vector field $\z_t \in L^\infty(\Omega, \mathbb{R}^N)$ with $\| \z_t \|_\infty \leq 1$ which satisfies
$$ (\z_t, D\chi_{\{ u > t\}}) = |D\chi_{\{ u > t\}}|,$$
we know by Corollary \ref{cor:conversetobgg} that $u$ is a function of locally least gradient, but can we reconstruct a divergence-free vector field $\z$ satisfying the desired properties from the vector fields $\z_t$? The answer is partially positive and is given in the Proposition below.

\begin{proposition}
Let $u \in BV_{\rm loc}(\Omega)$ be a function of locally least gradient. Then, if $\z$ is a vector field associated to $u$ through Theorem \ref{thm:characterisationonopensets} and $\z_t$ is a vector field associated to $\chi_{\{ u > t \}}$ through Theorem \ref{thm:characterisationonopensets}, we have
$$ \theta(\z, Du, \cdot) = \theta(\z_t, D\chi_{\{ u > t \}}, \cdot) \quad \mathcal{H}^{N-1}-\mbox{a.e. on } \partial^* \{ u > t \}$$
for $\mathcal{L}^1$-almost every $t \in \mathbb{R}$.
\end{proposition}

It is easy to see that the same result holds for $\{ u \geq t \}$ in place of $\{ u > t \}$. Furthermore, it is clear that we cannot state this result on the level of vector fields $\z$ and $\z_t$ themselves, i.e., that $\z = \z_t$ $\mathcal{H}^{N-1}$-a.e. on $\partial^* \{ u > t \}$, since $\z$ and $\z_t$ are only defined $\mathcal{L}^N$-a.e. This result allows for a reconstruction of $\z$ from the corresponding vector fields $\z_t$ for the superlevel sets except for the set on which $|Du| = 0$.

\begin{proof}
By the second proof of Theorem \ref{thm:bggtheorem1}, for every $t \in \mathbb{R}$ we have
$$ (\z, D\chi_{\{ u > t \}}) = |D\chi_{\{ u > t \}}| $$
as measures, hence
$$ \theta(\z, D\chi_{\{ u > t \} }, \cdot) = 1 \quad |D\chi_{\{ u > t \}}|-\mbox{a.e.}$$
By the co-area formula for the Anzellotti pairing (Proposition \ref{prop:coareapairing}), for $\mathcal{L}^1$-a.e. $t \in \mathbb{R}$ we have
$$ \theta(\z, Du, \cdot) = \theta(\z, D\chi_{\{ u > t \} }, \cdot) = 1  \quad |D\chi_{\{ u > t \}}|-\mbox{a.e.}$$
Similarly, by assumption, we also have
$$ (\z_t, D\chi_{\{ u > t \}}) = |D\chi_{\{ u > t \}}| $$
as measures, so
$$ \theta(\z_t, D\chi_{\{ u > t \} }, \cdot) = 1 \quad |D\chi_{\{ u > t \}}|-\mbox{a.e.}$$
Since (see \cite{EG})
\begin{equation}
|D\chi_{\{ u > t \}}| = \mathcal{H}^{N-1} \res \partial^* \{ u > t \},
\end{equation}
the claim follows.
\end{proof}

We turn our attention to one more issue concerning the definition of functions of least gradient. Definition \ref{dfn:leastgradient1} assumes that $u \in BV_{\rm loc}(\Omega)$ and Definition \ref{dfn:leastgradient2} assumes that $u \in BV(\Omega)$; a natural question is how these classes are related to each other. We begin by a thorough discussion of a simple one-dimensional example.

\begin{example}
Let $\Omega = (a,b) \subset \mathbb{R}$. Then, we can describe all functions of least gradient and all functions of locally least gradient:

\begin{enumerate}
\item[(a)] Let $u \in BV_{\rm loc}((a,b))$ be monotone. If $u$ is non-decreasing, then setting $\z \equiv 1$ we see that the pair $(u,\z)$ satisfies all conditions in Theorem \ref{thm:characterisationonopensets}; if $u$ is non-increasing, then for $\z \equiv - 1$ the pair $(u,\z)$ satisfies all conditions in Theorem \ref{thm:characterisationonopensets}. Thus, every monotone function is a function of locally least gradient. In the other direction, let $u \in BV_{\rm loc}((a,b))$ be a function of locally least gradient. By Theorem \ref{thm:bggtheorem1}, the boundary of every superlevel set consists of at most one point, so $u$ is monotone.

\item[(b)] Let $u \in BV(a,b))$ be monotone; in particular, since the total variation of $u$ is finite, we also have $u \in L^\infty((a,b))$ and there exist finite limits $u(a^+)$ and $u(b^-)$. If $u$ is non-decreasing, then setting $\z \equiv 1$ we see that the pair $(u,\z)$ satisfies all conditions in Theorem \ref{thm:characterisationonopensets}; if $u$ is non-increasing, then for $\z \equiv - 1$ the pair $(u,\z)$ satisfies all conditions in Theorem \ref{thm:characterisationonopensets} (in both cases with boundary values $h = u(a^+)$ at $a$ and $h = u(b^-)$ at $b$). Thus, every bounded monotone function is a function of least gradient. In the other direction, let $u \in BV((a,b))$ be a function of least gradient. By Theorem \ref{thm:bggtheorem1}, the boundary of every superlevel set consists of at most one point, so $u$ is monotone, and it is bounded since $BV((a,b)) \subset L^\infty((a,b))$.
\end{enumerate}

Thus, functions of locally least gradient coincide with monotone functions; and functions of least gradient coincide with bounded monotone functions.
\end{example}

One can rephrase the observation above in a slightly different way: in one dimension, if a function of locally least gradient is bounded, then it is a function of least gradient (in particular its boundary values $u(a^+), u(b^-)$ are well-defined and finite). Then, it does not matter if we perform the minimisation over $BV((a,b))$ or $BV_{\rm loc}((a,b))$ and the end result is the same. We now show that remains true also in higher dimensions for bounded Lipschitz domains: bounded functions of locally least gradient are functions of least gradient.

\begin{theorem}\label{thm:bounded}
Let $\Omega \subset \mathbb{R}^N$ be a bounded Lipschitz domain. Suppose that $u \in BV_{\rm loc}(\Omega) \cap L^\infty(\Omega)$ is a function of locally least gradient. Then, $u \in BV(\Omega)$ and $u$ is a function of least gradient.
\end{theorem}

Note that unlike the one-dimensional case, in higher dimensions there may exist unbounded functions of least gradient; by \cite[Theorem 5.1]{GMBook} it is enough to take $\Omega$ strictly convex and $u$ to be the solution to the least gradient problem \eqref{eq:leastgradientproblem} with boundary data $h \in L^1(\partial\Omega)$ which is continuous $\mathcal{H}^{N-1}$-a.e.

\begin{proof}
Fix $\varepsilon > 0$. Let 
$$\Omega_\varepsilon = \{ x \in \Omega: \, \mathrm{dist}(x,\partial\Omega) > \varepsilon \}.$$ 
Then, for $\varepsilon$ small enough $\Omega_\varepsilon$ has Lipschitz boundary \cite{Dok}. In particular, $u|_{\Omega_\varepsilon} \in BV(\Omega_\varepsilon)$; clearly, this restriction is also a function of locally least gradient in $\Omega_\varepsilon$, so by Proposition \ref{prop:equivalencesz} it is a function of least gradient in $\Omega_\varepsilon$. Take the associated vector field $\z$ from Proposition \ref{prop:mazonrossiseguradeleon}. By the Gauss--Green formula (Theorem \ref{thm:gaussgreen}) on $\Omega_\varepsilon$, we have
\begin{align}
\int_{\Omega_\varepsilon}|Du| = \int_{\Omega_\varepsilon} (\z,Du) &=
\int_{\Omega_\varepsilon} u \, \mathrm{div} \, \z \, dx + \int_{\partial \Omega_\varepsilon}
[\z,\nu^{\Omega_\varepsilon}] \, u
\, d\mathcal H^{N-1} \\
&=
\int_{\partial \Omega_\varepsilon}
[\z, \nu^{\Omega_\varepsilon}] \, u
\, d\mathcal H^{N-1} \leq \| \z \|_\infty
\int_{\partial \Omega_\varepsilon} |u| \, d\mathcal H^{N-1} \leq
\int_{\partial \Omega_\varepsilon} |u| \, d\mathcal H^{N-1}.
\end{align}
Now, since $u \in L^\infty(\Omega)$,
\[
\int_{\partial\Omega_{\varepsilon}} |u| \, d\mathcal H^{N-1} \leq \| u \|_{L^\infty(\Omega)} \mathcal{H}^{N-1}(\partial\Omega_\varepsilon),
\]
and since $\partial\Omega$ is Lipschitz, by the results of \cite{Dok} the right-hand side converges to $\| u \|_{L^\infty(\Omega)} \mathcal{H}^{N-1}(\partial\Omega)$, and hence is uniformly bounded for small $\varepsilon$ by a fixed constant $M > 0$. By the previous calculation, there exists a decreasing sequence $\varepsilon_n \rightarrow 0$ such that
\begin{equation}
\sup_{n \in \mathbb{N}} \, \int_{\Omega_{\varepsilon_n}} |Du| \leq M,
\end{equation}
so by the monotone convergence theorem
\begin{equation}
\int_\Omega |Du| = \lim_{n \to \infty} \int_{\Omega_{\varepsilon_n}} |Du| \leq M < \infty.
\end{equation}
Since $u \in L^1(\Omega)$, it holds that $u \in BV(\Omega)$. Now the last part of the statement follows immediately: since $\Omega$ is Lipschitz and $u \in BV(\Omega)$ is a function of locally least gradient, for any $g \in BV(\Omega)$ with $K := \mathrm{supp}(g) \Subset \Omega$ we have
\begin{equation}
\int_\Omega |Du| = \int_K |Du| + \int_{\Omega \setminus K} |Du| \leq \int_K |D(u+g)| + \int_{\Omega \setminus K} |D(u+g)| = \int_\Omega |D(u+g)|,
\end{equation}
where the inequality for the first summands follows from the fact that $u$ is a function of locally least gradient and the second summands are equal since the integral is calculated away from the support of $g$. Therefore, $u$ is a function of least gradient.
\end{proof}

In fact, the assumption that $\Omega$ is Lipschitz is not strictly needed; the result is formulated in this way since this is the standard setting for considering functions of least gradient due to the fact that traces of BV functions are well-defined. However, we can deduce that the total variation is finite also under weaker assumptions: for instance, assuming a condition introduced in \cite{Sch}, namely that $\Omega$ is bounded and
\begin{equation}\label{eq:regularitycondition}
P(\Omega, \mathbb{R}^N) = \mathcal{H}^{N-1}(\Omega)
\end{equation}
we get the following result.

\begin{corollary}
Let $\Omega \subset \mathbb{R}^N$ be a bounded open set satisfying \eqref{eq:regularitycondition}. Suppose that $u \in BV_{\rm loc}(\Omega) \cap L^\infty(\Omega)$ is a function of locally least gradient. Then, $u \in BV(\Omega)$.
\end{corollary}

\begin{proof}
Instead of the approximating sets $\Omega_\varepsilon$ from the proof of Theorem \ref{thm:bounded}, let us take the sequence $\Omega_k$ given by \cite[Lemma 2.10]{SS1} (see also \cite{Sch}), namely: $\Omega_k$ is an increasing sequence of open sets with smooth boundary; $\Omega = \bigcup_{k = 1}^\infty \Omega_k$; and $P(\Omega_k,\mathbb{R}^N) \to P(\Omega, \mathbb{R}^N)$. Then, the proof proceeds as above with $\Omega_k$ in place of the sequence $\Omega_{\varepsilon_n}$, and the uniform bound comes from the convergence of perimeters (which for sets with smooth boundary agree with the $\mathcal{H}^{N-1}$-measure of the boundary).
\end{proof}

In fact, what is needed in the proof is not really the condition \eqref{eq:regularitycondition}, but the fact that there exists a Lipschitz (or smooth) approximating sequence $\Omega_k$ from the inside of $\Omega$ whose surface area is uniformly bounded. This is the case for a much larger class of domains: a simple case is the slit disk in $\mathbb{R}^2$. Note that in this case we obtain that $u \in BV(\Omega)$, but there is no notion of trace on the interior slit, and so the least gradient problem in the usual form proposed in \cite{SWZ} is ill-posed.

\begin{remark}
All the results in this Section are also valid for the anisotropic variant of functions of least gradient. Namely, let $\phi: \overline{\Omega} \times \mathbb{R}^N \rightarrow [0,\infty)$ be a continuous function such that for all $x \in \overline{\Omega}$ the function $\phi(x,\cdot)$ is a norm and this family is uniformly equivalent to the Euclidean norm, and denote by $\int_{\Omega} |Du|_\phi$ the total variation calculated with respect to $\phi$; for precise definitions we refer to \cite{AB} or Appendix A in \cite{GMBook}. Then, functions of locally $\phi$-least gradient are defined as those $u \in BV_{loc}(\Omega)$ for which 
\begin{equation}
\int_{K} |Du|_\phi \leq \int_K |D(u+g)|_\phi
\end{equation}
for all $g \in BV_{loc}(\Omega)$ with compact support $K \subset \Omega$ (analogously to Definition \ref{dfn:leastgradient1}). The anisotropic least gradient problem on Lipschitz domains was introduced in \cite{JMN,Maz}; see also the recent monograph \cite{GMBook}.

All the techniques used in this Section have their anisotropic counterparts: properties of anisotropic BV functions analogous to the isotropic ones have been established in \cite{AB}; and the well-posedness of the Anzellotti pairing and its main properties, including the Gauss--Green formula, have been shown in \cite{CFM,Moll}. The only result without a proof in the literature in the anisotropic case is the co-area formula for the Anzellotti pairing, but once existence of the pairing and the fact that it is a Radon measure is established the proof follows exactly as in \cite[Appendix C]{ACMBook}. Therefore, one can show exactly the same results in the anisotropic case using the same proof strategy with very minor modifications. We opted not to do this to simplify the presentation.
\end{remark}

\section{Three extension properties for divergence-measure vector fields}\label{sec:4}

Our next goal is to simplify the reasoning and search for generalisations of the results of \cite{BGG}. We start with Lemma 1 and Lemma 2 of \cite{BGG}, which give sufficient pointwise conditions for being a function of least gradient which are be applicable in the proof of Theorem A in \cite{BGG}. We state these results below for convenience (note the notation which is adapted to the one of the current paper: in particular, in the conclusion $u$ is a function of {\it locally} least gradient). Throughout the whole Section, $\Omega$ denotes an open subset of $\mathbb{R}^N$.

\begin{lemma}[\cite{BGG}, Lemma 1]\label{lem:bgglemma1}
Let $u \in W^{1,1}_{\rm loc}(\Omega)$ be such that 
$$\mathcal{L}^N(\{ x \in \Omega: \, |\nabla u(x)| = 0  \}) = 0.$$
Assume that $S \subset \Omega$ is relatively closed in $\Omega$ with 
$$\mathcal{H}^{N-1}(S) = 0$$
and there exists $\z \in L^\infty(\Omega, \R^N)$ with $|\z| \leq 1$, $\z = \frac{\nabla u}{|\nabla u|}$ in $\Omega \setminus S$ and $\mathrm{div} \, \z = 0$ in $\mathcal D'(\Omega \setminus S)$. Then, $u$ is of locally least gradient in $\Omega$.
\end{lemma}

\begin{lemma}[\cite{BGG}, Lemma 2]\label{lem:bgglemma2}
Let $u \in C^2(\Omega \setminus S)$, where $S\subset\Omega$ is relatively closed with
$$\mathcal{H}^{N-1}(S \cap K) < \infty$$
for every compact set $K \Subset \Omega$. Assume that $|\nabla u| \neq 0$ in $\Omega \setminus S$ and there exists $\z \in C^0(\overline\Omega, \R^N)$ with $|\z| \leq 1$, $\z = \frac{\nabla u}{|\nabla u|}$ in $\Omega \setminus S$ and $\mathrm{div} \, \z = 0$ in $\mathcal D'(\Omega \setminus S)$. Then, $\mathrm{div} \, \z = 0$ in $\mathcal D'(\Omega)$.
\end{lemma}

We will now show that these two results have much simplified proofs and can be significantly generalised using the modern divergence-measure vector fields framework. We start with the following observation, which is an immediate consequence of the result of \v{S}ilhavy on the absolute continuity of $\mathrm{div}(\z)$ with respect to $\mathcal{H}^{N-1}$ (Theorem \ref{thm:silhavy}).

\begin{corollary}
Let $S\subset\Omega$ be relatively closed with
$\mathcal{H}^{N-1}(S)=0$. Suppose that $\z \in \mathcal{DM}^\infty(\Omega)$ is such that $\mathrm{div} \, \z\res(\Omega \setminus S)=0$. Then,
$\mathrm{div} \, \z = 0$.
\end{corollary}

\begin{proof}
By Theorem \ref{thm:silhavy}, we have $|\mathrm{div} \, \z|(S) = 0$, thus
\begin{equation*}
\mathrm{div} \, \z = \mathrm{div} \, \z\res(\Omega \setminus S) + \mathrm{div} \, \z\res S = 0
\end{equation*}
as measures, hence also in the distributional sense.
\end{proof}

However, in the statement of Lemma \ref{lem:bgglemma1}, we do not assume that $\z$ is a divergence-measure vector field in the whole $\Omega$; we only have information on $\mathrm{div} \, \z$ on $\Omega \setminus S$ and a geometric assumption on $S$. Therefore, we must prove the result directly without this assumption. We use similar cutoff functions as in \cite{BGG} in a different way, leading to the following several results in the spirit of Lemma \ref{lem:bgglemma1} and Lemma \ref{lem:bgglemma2}: an extension result for sets of $\mathcal{H}^{N-1}$-measure zero; an extension result for sets of $\mathcal{H}^{N-1}$-locally finite measure and continuous vector fields; and an extension result for sets with locally Lipschitz boundary and vector fields with continuous normals across the interface.

\begin{theorem}\label{thm:generalisationoflemmas1}
Let $S \subseteq \Omega$ be relatively closed with
$\mathcal{H}^{N-1}(S)=0$. Suppose that $\z \in L^\infty_{\rm loc}(\Omega,\R^N)$. Then, if $\mathrm{div} \, \z = 0$ in $\mathcal{D}'(\Omega \setminus S)$, then $\mathrm{div} \, \z = 0$ in
$\mathcal{D}'(\Omega)$. In particular, $\z \in \mathcal{DM}^\infty_{\rm loc}(\Omega)$.
\end{theorem}

\begin{proof}
Take a test function $\varphi \in C_{\rm c}^\infty(\Omega)$. We first observe that
$$ \mathcal{H}^{N-1}(S \cap \mathrm{supp}(\varphi)) \leq \mathcal{H}^{N-1}(S) = 0.$$
Hence, by the definition of the Hausdorff measure, for every $\delta > 0$ and $\varepsilon > 0$ there exists an at most countable family of balls $B_i$ with centers $x_i$ and radii $r_i < \delta$ such that
$$ S \cap \mathrm{supp}(\varphi) \subseteq \bigcup_{i \in \mathbb{N}} B_i $$
and
$$ \sum_{i \in \mathbb{N}} r_i^{N-1} < \varepsilon. $$
Since the set $S \cap \mathrm{supp}(\varphi)$ is compact, we may take this covering to be finite, i.e.,
$$ S \cap \mathrm{supp}(\varphi) \subseteq \bigcup_{i = 1}^M B_i \qquad \mbox{with} \qquad \sum_{i = 1}^M r_i^{N-1} < \varepsilon. $$
Now, choose a cutoff function $\eta$ to be defined as follows: denoting by $2B_i$ the ball with the same center as $B_i$ and twice the radius, let $\eta_i \in C_{\rm c}^\infty(\Omega)$ be such that
$$ \eta_i = 1 \mbox{ on } B_i; \quad \eta_i = 0 \mbox{ on } \Omega \setminus 2 B_i; \quad 0 \leq \eta_i \leq 1; \quad |\nabla \eta_i| \leq \frac{2}{r_i}.$$
Then, we set
\begin{equation*}
\eta(x) := \max_{1 \leq i \leq M} \eta_i(x).
\end{equation*}
Then, $\eta \in \mathrm{Lip}_{\rm c}(\Omega)$, and splitting
$$ \varphi = \varphi \eta + \varphi(1 - \eta) $$
we can take both functions on the right-hand side as test functions in the definition of divergence (they are Lipschitz and can be uniformly approximated by smooth functions). Therefore, since 
$$\mbox{supp}(\varphi(1-\eta)) \subseteq \Omega \setminus S$$
and $\mathrm{div} \, \z = 0$ in $\mathcal{D}'(\Omega \setminus S)$, we have
$$
\bigl| \langle \mathrm{div} \, \z, \varphi(1 - \eta) \rangle \bigr| = \int_\Omega \varphi(1 - \eta) \,  \mathrm{div} \, \z \, dx = 0.$$
For the second term, note that $\eta$ is differentiable a.e. and $|\nabla \eta| \leq \sum_{i = 1}^M |\nabla \eta_i|$ a.e. Therefore,
\begin{align*}
\int_\Omega |\nabla \eta| \, dx &\leq \int_\Omega \left(\sum_{i = 1}^M |\nabla \eta_i|\right) \, dx = \sum_{i = 1}^M \int_\Omega |\nabla \eta_i| \, dx = \sum_{i = 1}^M \int_{2B_i \setminus B_i} |\nabla \eta_i| \, dx \\
&\leq \sum_{i = 1}^M \int_{2B_i \setminus B_i} \frac{2}{r_i} \, dx = \sum_{i = 1}^M \frac{2}{r_i} \bigl| 2B_i \setminus B_i \bigr| = 2(2^N-1) \omega_N \sum_{i = 1}^M r_i^{N-1} \leq 2 (2^N-1) \omega_N \varepsilon.
\end{align*}
Hence, $\int_\Omega |\nabla \eta| \, dx$ is controlled by $\varepsilon$ up to a multiplicative constant depending only on the dimension; this allows us to control the term $\bigl| \langle \mathrm{div} \, \z, \varphi \eta \rangle \bigr|$ in the following way:
\begin{align*}
\bigl| \langle \mathrm{div} \, \z, \varphi\eta \rangle \bigr| = \bigl| \langle \z, \nabla (\varphi\eta) \rangle \bigr| &= \bigg| \int_\Omega (\z \cdot \nabla \eta) \varphi \, dx + \int_\Omega (\z \cdot \nabla \varphi) \eta \, dx \bigg| \\
&\leq \int_\Omega |\z| \cdot |\nabla \eta| \cdot |\varphi| \, dx + \int_\Omega |\z| \cdot |\nabla \varphi| \cdot |\eta| \, dx \\
&\leq \| \z \|_{L^\infty(\mathrm{supp}(\varphi), \mathbb{R}^N)} \big[ \| \varphi \|_\infty \cdot 2 (2^N-1) \omega_N \varepsilon + \| \nabla \varphi \|_\infty \cdot 2^N \omega_N \sup_{i = 1,...,M} r_i^N \big] \\
&\leq \| \z \|_{L^\infty(\mathrm{supp}(\varphi), \mathbb{R}^N)} \big[ \| \varphi \|_\infty \cdot 2 (2^N-1) \omega_N + \| \nabla \varphi \|_\infty \cdot 2^N \omega_N \big] \varepsilon,
\end{align*}
where in the last inequality we took $\varepsilon = \delta^N$ (remember that $\delta,\varepsilon > 0$ were free parameters). Since $\varepsilon > 0$ is arbitrary and other expressions on the right-hand side depend only on the local $L^\infty$ norm of $\z$, the $L^\infty$ norms of $\varphi$ and $\nabla\varphi$, and constants depending only on the dimension, letting $\varepsilon \to 0$ we obtain that
$$ \bigl| \langle \mathrm{div} \, \z, \varphi\eta \rangle \bigr| = 0,$$
and consequently
$$ \bigl| \langle \mathrm{div} \, \z, \varphi \rangle \bigr| = \bigl| \langle \mathrm{div} \, \z, \varphi\eta \rangle \bigr| + \bigl| \langle \mathrm{div} \, \z, \varphi(1 - \eta) \rangle \bigr| = 0.$$
This shows that $\z$ is divergence-free in $\Omega$ in the sense of distributions as claimed. In particular, $\mathrm{div} \, \z = 0$ a.e. in $\Omega$ and consequently $\z \in \mathcal{DM}^\infty(\Omega)$.
\end{proof}

To recover the statement of Lemma \ref{lem:bgglemma1}, we need to connect this result with functions of locally least gradient; this will be done using Theorem \ref{thm:characterisationonopensets}. We first state a generalisation of \cite[Lemma 1]{BGG} using the divergence-measure vector fields framework.

\begin{proposition}[Generalisation of Lemma 1 in \cite{BGG}]\label{prop:bgglemma1generalisation}
Let $S\subset\Omega$ be relatively closed with
$\mathcal{H}^{N-1}(S)=0$. Suppose that $\z \in L^\infty(\Omega,\R^N)$ is such that $\| \z \|_\infty \leq 1$ and $\mathrm{div} \, \z = 0$ in $\mathcal D'(\Omega \setminus S)$. Let $u \in BV_{\rm loc}(\Omega)$. Then, if additionally
\begin{equation}\label{eq:generalisedlemma1bgg}
(\z,Du) = |Du|
\end{equation}
as measures, then $u$ is a function of locally least gradient in $\Omega$.
\end{proposition}

Observe that under the other assumptions of the Proposition condition \eqref{eq:generalisedlemma1bgg} is well-defined: by Theorem \ref{thm:generalisationoflemmas1} it holds that $\mathrm{div} \, \z = 0$ in $\mathcal D'(\Omega)$, hence $\z \in \mathcal{DM}^\infty(\Omega)$ with $\mathrm{div} \, \z \in L^N(\Omega)$, and the pairing $(\z,Du)$ on the left-hand side is well-defined.

\begin{proof}
It is enough to observe that the second set of conditions in Theorem \ref{thm:characterisationonopensets} is satisfied: indeed, by Theorem \ref{thm:generalisationoflemmas1} it holds that $\z \in \mathcal{DM}^\infty(\Omega)$ and $\mathrm{div} \, \z = 0$ in $\mathcal D'(\Omega)$; and the condition $(\z,Du) = |Du|$ is assumed. Thus, $u$ is a function of locally least gradient in $\Omega$.
\end{proof}

The original statement of \cite[Lemma 1]{BGG} immediately follows.

\begin{proof}[Proof of Lemma \ref{lem:bgglemma1}]
We directly apply Proposition \ref{prop:bgglemma1generalisation}: since $u \in W^{1,1}_{\rm loc}(\Omega)$, we also have $u \in BV_{\rm loc}(\Omega)$. Taking $\z = \frac{\nabla u}{|\nabla u|}$ on $\{ |\nabla u| > 0 \}$ and extending it arbitrarily to $\Omega$ with $L^\infty$-norm one, it immediately follows that the assumptions on $\z$ and $S$ are satisfied since by property \eqref{eq:pairinginW11} 
$$ 
\int_B (\z, Du) = \int_B \z \cdot \nabla u \, dx = \int_{B \cap \{ |\nabla u| > 0 \}} \z \cdot \nabla u \, dx = \int_{B \cap \{ |\nabla u| > 0 \}} |\nabla u| \, dx = \int_{B} |\nabla u| \, dx,
$$
hence $(\z,Du) = |Du|$ as measures.
\end{proof}

We now consider a different direction in which the results of \cite{BGG} may be generalised in the context of divergence-measure vector fields: by assuming continuity of the vector field, we may enlarge the singular set to have locally finite $\mathcal{H}^{N-1}$-measure.

\begin{theorem}\label{thm:generalisationoflemmas2}
Let $S \subseteq \Omega$ be relatively closed with
\begin{equation}\label{eq:assumptionfinitehausdorff}
\mathcal{H}^{N-1}(S \cap K) < \infty
\end{equation}
for every compact set $K \Subset \Omega$. Suppose that $\z \in C(\Omega,\R^N)$. Then, if $\mathrm{div} \, \z = 0$ in $\mathcal{D}'(\Omega \setminus S)$, then $\mathrm{div} \, \z = 0$ in
$\mathcal{D}'(\Omega)$. In particular, $\z \in \mathcal{DM}^\infty_{\rm loc}(\Omega)$.
\end{theorem}

\begin{proof}
We proceed similarly to the proof of Theorem \ref{thm:generalisationoflemmas1} with a different choice of the cutoff function. Take a test function $\varphi \in C_{\rm c}^\infty(\Omega)$.  By assumption \eqref{eq:assumptionfinitehausdorff}, we have
$$ L := \mathcal{H}^{N-1}(S \cap \mathrm{supp}(\varphi)) < \infty.$$
By the definition of the Hausdorff measure, for every $\delta > 0$ there exists an at most countable family of balls $B_i$ with centers $x_i$ and radii $r_i < \delta$ such that
$$ S \cap \mathrm{supp}(\varphi) \subseteq \bigcup_{i \in \mathbb{N}} B_i $$
and
$$ \sum_{i \in \mathbb{N}} r_i^{N-1} < L + 1. $$
Since the set $S \cap \mathrm{supp}(\varphi)$ is compact, we may take this covering to be finite, i.e.,
$$ S \cap \mathrm{supp}(\varphi) \subseteq \bigcup_{i = 1}^M B_i \qquad \mbox{with} \qquad \sum_{i = 1}^M r_i^{N-1} < L + 1. $$
We now make a similar calculation as in the proof of Theorem \ref{thm:generalisationoflemmas1}. The first step is to choose $\delta_0 \in (0,1)$ small enough so that the set
\[
U := \{ x \in \Omega: \mathrm{dist}(x, \mathrm{supp}(\varphi)) \leq \delta_0 \}
\]
is a compact subset of $\Omega$, and then assign to this $\delta$ the family of balls described above; in particular,
$$ S \cap \mathrm{supp}(\varphi) \subseteq \bigcup_{i = 1}^M B_i \subseteq U. $$
By assumption, the vector field $\z$ is continuous on the compact set $U$, so it admits a modulus of continuity of $U$; in other words, the function
\[
\omega(\delta) := \sup\{ |\z(x) - \z(y)| : \, x,y \in U, \, |x-y| \leq \delta \}
\]
satisfies $\omega(\delta) \rightarrow 0$ when $\delta \rightarrow 0$.

Now, we choose a cutoff function $\eta$ in the following way: for all $i = 1, ..., M$ we pick $\eta_i \in C_{\rm c}^\infty(B_i)$ such that for some constant $C_0 > 0$ (independent of the radius) it holds that
\begin{equation}
0 \leq \eta_i \leq 1  \qquad \text{and} \qquad
\| \nabla \eta_i \|_\infty \leq C_0 r_i^{-1},
\end{equation}
and we require that
$$ \sum_{i = 1}^M \eta_i = 1
\, \text{ on a neighbourhood of } S \cap \text{supp}(\varphi).$$
Then, we set
\[
\eta := \sum_{i = 1}^M \eta_i.
\]
Clearly, $\eta \in C_{\rm c}^\infty(\Omega)$, and splitting
$$ \varphi = \varphi \eta + \varphi(1 - \eta) $$
we can take both functions on the right-hand side as test functions in the definition of divergence. Since 
$$\mbox{supp}(\varphi(1-\eta)) \subseteq \Omega \setminus S$$
and $\mathrm{div} \, \z = 0$ in $\mathcal{D}'(\Omega \setminus S)$, we again have
$$
\bigl| \langle \mathrm{div} \, \z, \varphi(1 - \eta) \rangle \bigr| = \int_\Omega \varphi(1 - \eta) \,  \mathrm{div} \, \z \, dx = 0.$$
The term $\bigl| \langle \mathrm{div} \, \z, \varphi \eta \rangle \bigr|$ is instead controlled using the modulus of continuity $\omega$ in the following way: for any $i = 1, ..., M$ we have
\begin{equation}
-\langle \mathrm{div} \, \z, \varphi\eta_i \rangle = \langle \z, \nabla (\varphi\eta_i) \rangle = \int_\Omega \z \cdot \nabla (\varphi \eta_i) \, dx = \int_{B_i} \z \cdot \nabla (\varphi \eta_i) \, dx 
\end{equation}
since $\mathrm{supp}(\varphi \eta_i) \subseteq B_i$. Thus, in the last integral we can modify $\z$ by an additive constant without changing the value of the integral; thus, we have
\begin{equation}
-\langle \mathrm{div} \, \z, \varphi\eta_i \rangle =  \int_{B_i} \z \cdot \nabla (\varphi \eta_i) \, dx =  \int_{B_i} (\z - \z(x_i)) \cdot \nabla (\varphi \eta_i) \, dx.
\end{equation}
Therefore,
\begin{align*}
\bigl| \langle \mathrm{div} \, \z, \varphi\eta_i \rangle \bigr| = \bigl| \langle \z, \nabla (\varphi\eta_i) \rangle \bigr| &= \bigg| \int_{B_i} (\z - \z(x_i)) \cdot \nabla (\varphi \eta_i) \, dx \bigg| \\
&= \bigg| \int_{B_i} ((\z - \z(x_i)) \cdot \nabla \eta_i) \varphi \, dx + \int_{B_i} ((\z - \z(x_i)) \cdot \nabla \varphi) \eta_i \, dx \bigg| \\
&\leq \int_{B_i} |\z - \z(x_i)| \cdot |\nabla \eta_i| \cdot |\varphi| \, dx + \int_{B_i} |\z - \z(x_i)| \cdot |\nabla \varphi| \cdot |\eta_i| \, dx \\
&\leq \int_{B_i} \omega(\delta) \cdot \frac{C_0}{r_i} \cdot \| \varphi \|_\infty \, dx + \int_{B_i} \omega(\delta) \cdot \| \nabla \varphi \|_\infty \, dx \\
&\leq \omega(\delta) \big[ \| \varphi \|_\infty \cdot C_0 \omega_N r_i^{N-1} + \| \nabla \varphi \|_\infty \cdot \omega_N r_i^{N} \big] \\
&= \big[ \| \varphi \|_\infty \cdot C_0 \omega_N + \| \nabla \varphi \|_\infty \cdot \omega_N \big] r_i^{N-1} \omega(\delta) =: C_1 r_i^{N-1} \omega(\delta),
\end{align*}
since $\omega$ is a modulus of continuity of $\z$ on $B_i$ and $r_i < 1$. Therefore,
\begin{equation}
\bigl| \langle \mathrm{div} \, \z, \varphi \eta \rangle \bigr| = \bigl| \sum_{i = 1}^M \langle \mathrm{div} \, \z, \varphi \eta_i \rangle \bigr| \leq \sum_{i = 1}^M \bigl| \langle \mathrm{div} \, \z, \varphi \eta_i \rangle \bigr| \leq \sum_{i = 1}^M C_1 r_i^{N-1} \omega(\delta) \leq C_1 (L + 1) \omega(\delta).
\end{equation}
Since $\delta > 0$ is arbitrary and $C_1$ does not depend on the covering, letting $\delta \rightarrow 0$ we obtain
$$ \bigl| \langle \mathrm{div} \, \z, \varphi\eta \rangle \bigr| = 0,$$
and consequently
$$ \bigl| \langle \mathrm{div} \, \z, \varphi \rangle \bigr| = \bigl| \langle \mathrm{div} \, \z, \varphi\eta \rangle \bigr| + \bigl| \langle \mathrm{div} \, \z, \varphi(1 - \eta) \rangle \bigr| = 0.$$
This shows that $\z$ is divergence-free in $\Omega$ in the sense of distributions as claimed. In particular, $\mathrm{div} \, \z = 0$ a.e. in $\Omega$ and consequently $\z \in \mathcal{DM}^\infty(\Omega)$.
\end{proof}

From this result we immediately recover the original statement of \cite[Lemma 2]{BGG}. Note that the assumptions on the structure of $\z$, i.e., that $\z = \frac{\nabla u}{|\nabla u|}$ and the regularity of $u$ are in fact superfluous.

\begin{proof}[Proof of Lemma \ref{lem:bgglemma2}]
It is enough to apply Theorem \ref{thm:generalisationoflemmas2} to the vector field $\z$ which is the continuous extension of $\frac{\nabla u}{|\nabla u|}$ to $\Omega$.
\end{proof}

The last extension result is a slightly altered version of the previous one (Theorem \ref{thm:generalisationoflemmas2}). We assume more on the geometry of the set $S$ (we require it to be a Lipschitz interface which splits the domain into two parts), but less on the vector field: we do not require its continuity, but merely continuity of its normal component across the interface $S$. This is perhaps the easiest of the three generalisations, since due to the simple geometric situation we can use standard tools such as the Gauss--Green formula.

\begin{theorem}\label{thm:generalisationoflemmas3}
Let $S \subset \Omega$ be a relatively closed and locally Lipschitz hypersurface which splits $\Omega$ into two open sets $\Omega^+, \Omega^-$, i.e.,
$$ \Omega = \Omega^+ \cup \Omega^- \cup S$$
and
$$ S = \partial\Omega^+ \cap \partial\Omega^- \cap \Omega.$$
Suppose that
$\z \in L^\infty_{\rm loc}(\Omega, \R^N)$ satisfies $\mathrm{div} \, \z = 0$ in $\mathcal{D}'(\Omega \setminus S)$ and denote by $[\z,\nu]^+$ and $[\z,\nu]^-$ the weak normal traces of $\z$ from $\Omega^+$ and $\Omega^-$ respectively. If
\begin{equation}\label{eq:normalcont}
[\z,\nu]^+ = -[\z,\nu]^- \qquad \mathcal{H}^{N-1} \text{-a.e. on } S,
\end{equation}
then
\[
\mathrm{div} \, \z = 0
\qquad\text{in }\mathcal{D}'(\Omega).
\]
In particular, $\z \in \mathcal{DM}^\infty_{\rm loc}(\Omega)$.
\end{theorem}

Condition \eqref{eq:normalcont} corresponds to the continuity of $\z$ in the normal direction, since the normals from $\Omega^+$ and $\Omega^-$ have opposite signs. Note that under the other assumptions of the theorem $[\z,\nu]^+$ and $[\z,\nu]^-$ are well-defined: we can fill $\Omega^\pm$ from the inside by sets with Lipschitz boundary, with their boundaries including an increasing sequence subset of $S$, apply the existence result in each of these approximating sets and observe that such constructed weak normal traces must coincide.

\begin{proof}
Observe that it is enough to prove the claim locally in a neighbourhood of some $x_0 \in S$. Indeed, if we show that for every $x_0 \in S$ there exists a ball $B \Subset \Omega$ containing $x_0$ such that
\begin{equation}\label{eq:claim}
\int_U \z \cdot \nabla \varphi \, dx = 0
\qquad\forall\,\varphi\in C_{\rm}^\infty(B),
\end{equation}
a covering argument and a partition of unity concludes the proof. To see this, fix $\varphi \in C_{\rm c}^\infty(\Omega)$. Since $\mathrm{supp}(\varphi)$ is compact, we may cover it with finitely
many balls $\{ B_i \}_{i = 1}^M$ as above and finitely many balls $\{ B_i \}_{i = M+1}^{M'}$ contained in $\Omega \setminus S$. Choose a smooth partition of unity $\{\zeta_i\}_{i = 1}^{M'}$ subordinate to this covering. By definition, for all $i = 1, ..., M'$ we have $\zeta_i \varphi \in C_{\rm c}^\infty(B_i)$; for $i = M+1, ..., M'$ the assumption that $\mathrm{div} \, z=0$ in $\mathcal {D}'(\Omega \setminus S)$ directly yields
\[
\int_\Omega \z\cdot \nabla(\zeta_i \varphi) \, dx = \int_{B_i} \z \cdot \nabla(\zeta_i \varphi) \, dx = 0,
\]
and for $i = 1, ..., M$, if \eqref{eq:claim} holds in each $B_i$, we again have the same equality. Thus, since $\zeta_i$ is a partition of unity,
\[
\int_\Omega \z \cdot \nabla \varphi \, dx = \sum_{i = 1}^{M'} \int_{B_i} \z \cdot \nabla(\zeta_i \varphi) \, dx = 0,
\]
which proves that $\mathrm{div} \, \z = 0$ in $\mathcal{D}'(\Omega)$.

Thus, it suffices to prove the initial claim that for every $x_0 \in S$ there exists a ball $B \Subset \Omega$ containing~$x_0$ such that \eqref{eq:claim} holds. Since $S$ is locally Lipschitz, we may choose $r > 0$ small enough so that the ball $B = B(x_0,r)$ is such that
$$ B^+ := B \cap \Omega^+ \quad \mbox{and} \quad B^- := B \cap \Omega^- $$
have Lipschitz boundary. Since $\z \in L^\infty(B^\pm, \mathbb{R}^N)$ and $\mathrm{div} \, \z = 0$ in $B^\pm$, we have that $\z \in \mathcal{DM}^\infty(B^\pm)$ and thus $[\z, \nu]^+$ and $[\z, \nu]^-$ are well defined. By the Gauss--Green formula (Theorem \ref{thm:gaussgreen}), we have
\[ \int_{B^+} \z \cdot \nabla \varphi \, dx = \int_{ S \cap B^+} \varphi \, [\z,\nu]^+ \, d\mathcal{H}^{N-1} \]
and similarly
\[ \int_{B^-} \z \cdot \nabla \varphi \, dx = \int_{ S \cap B^-} \varphi \, [\z,\nu]^- \, d\mathcal{H}^{N-1}. \]
Therefore,
\begin{align}
\int_{B} \z \cdot \nabla \varphi \, dx &= \int_{S \cap B^+} \varphi \, [\z,\nu]^+ \, d\mathcal{H}^{N-1} + \int_{S \cap B^-} \varphi \, [\z,\nu]^- \, d\mathcal{H}^{N-1} \\
&= \int_{S \cap B} \varphi \, ([\z,\nu]^+ + [\z,\nu]^-) \, d\mathcal{H}^{N-1} = 0,
\end{align}
concluding the proof.
\end{proof}

\begin{remark}
In all three main results (Theorems \ref{thm:generalisationoflemmas1}, \ref{thm:generalisationoflemmas2} and \ref{thm:generalisationoflemmas3}) we assume that $\z \in L^\infty_{\rm loc}(\Omega, \mathbb{R}^N)$, and at the end we obtain $\z \in \mathcal{DM}^\infty_{\rm loc}(\Omega)$. As is clearly visible from the proofs, if we assume that $\z \in L^\infty(\Omega, \mathbb{R}^N)$, we obtain that $\z \in \mathcal{DM}^\infty(\Omega)$.
\end{remark}

\begin{example}
Let $\Omega = B(0,r) \subset \mathbb{R}^2$ and $S = (-r,r) \times \{ 0 \} \subset \Omega$. Take 
$$\z = \twopartdef{(0,1)}{y > 0;}{(0,-1)}{y < 0.}$$
Clearly, $\z \in L^\infty(\Omega, \mathbb{R}^2)$ and $\mathrm{div} \, \z = 0$ in $\Omega \setminus S$. However, $\mathrm{div} \, \z = -2 \mathcal{H}^1 \res S \neq 0$. This shows that:
\begin{enumerate}
\item[(a)] Without the assumption $\mathcal{H}^1(S) = 0$ in Theorem \ref{thm:generalisationoflemmas1}, or

\item[(b)] Without continuity of $\z$ in Theorem \ref{thm:generalisationoflemmas2} (or continuity in the normal direction in Theorem \ref{thm:generalisationoflemmas3})
\end{enumerate}
the statement that $\mathrm{div} \, \z = 0$ in $\Omega$ may fail.
\end{example}

We conclude this part with the following observation. The original results from \cite{BGG}, Lemma 1 and Lemma 2 (stated here as Lemma \ref{lem:bgglemma1} and Lemma \ref{lem:bgglemma2} respectively), are stated specifically for the vector field $\frac{\nabla u}{|\nabla u|}$ and their proofs relied on this structure, and thus were relevant only for the classical least gradient problem. The new versions (Theorems \ref{thm:generalisationoflemmas1}, \ref{thm:generalisationoflemmas2} and \ref{thm:generalisationoflemmas3}) are stated for general divergence-measure vector fields and thus are applicable, and allow for an immediate generalisation of Proposition \ref{prop:bgglemma1generalisation}, to more general problems with linear growth including anisotropic cases.

\bibliographystyle{plain}

\end{document}